\documentclass[11pt]{amsart}
\usepackage[T1]{fontenc}
\usepackage{lmodern,microtype}
\usepackage[a4paper,margin=27mm,headheight=14pt]{geometry}
\usepackage{amsmath,amssymb,amsthm,mathtools}
\usepackage{booktabs,longtable,array,enumitem,xcolor}
\usepackage[colorlinks=true,linkcolor=blue!45!black,citecolor=blue!45!black,urlcolor=blue!55!black]{hyperref}
\usepackage{url}
\usepackage{tikz}
\setlist{nosep}
\newtheorem{theorem}{Theorem}[section]
\newtheorem{lemma}[theorem]{Lemma}
\newtheorem{proposition}[theorem]{Proposition}
\newtheorem{corollary}[theorem]{Corollary}
\theoremstyle{definition}

\newtheorem{example}[theorem]{Example}
\theoremstyle{remark}
\newtheorem{remark}[theorem]{Remark}
\newcommand{\C}{\mathbb C}
\newcommand{\Z}{\mathbb Z}
\newcommand{\GG}{\mathbb G_m}
\newcommand{\Dfull}{\mathcal D}
\newcommand{\Drw}{\mathbb D}
\newcommand{\Ufull}{\mathcal U_{\mathrm{full}}}
\newcommand{\Urw}{\mathcal U_{\mathrm{rw}}}
\newcommand{\SL}{\operatorname{SL}}
\newcommand{\GL}{\mathrm{GL}}

\DeclareMathOperator{\Supp}{supp}
\newcommand{\Red}{R}
\DeclareMathOperator{\Stab}{Stab}
\DeclareMathOperator{\Dil}{Dil}
\DeclareMathOperator{\codim}{codim}
\DeclareMathOperator{\rk}{rank}

\DeclareMathOperator{\diag}{diag}

\DeclareMathOperator{\coker}{coker}

\title[On Reduced-Word and Full Cluster Deep Loci]{On Reduced-Word and Full Cluster Deep Loci:\\Equality Criteria and Strict Inclusions}
\author{QUAN HANWEN}
\thanks{\textit{Email:}~\href{mailto:quanhanwen@hotmail.com}{\texttt{quanhanwen@hotmail.com}}}
\date{November 27, 2026}
\hypersetup{pdftitle={On Reduced-Word and Full Cluster Deep Loci: Equality Criteria and Strict Inclusions},pdfauthor={QUAN HANWEN}}
\begin{document}
\begin{abstract}
We compare the reduced-word and full cluster atlases on type-A double Bruhat cells, and give a condition for the equality of their deep loci in some cased. For diagonal and one-sided pairs, the two deep loci be the same if and only if the permutation is smooth freely braided. For Coxeter pairs, equality holds iff the two Coxeter elements coincide. In $\SL_n$ with $n\ge4$, either permutation being longest forces strict inclusion. The proofs combine Schubert-coordinate support graphs, incidence forests, and cactus peeling.
\end{abstract}
\maketitle
{\small\tableofcontents}
\section{Introduction}
\label{sec:introduction}

Let $x$ be a matrix in a double Bruhat cell. Each double reduced word
gives a list of minors. If they are all nonzero at $x$, then $x$ lies in
the corresponding cluster torus, which we call a \emph{word torus}.
Even when the cluster algebra has infinitely many clusters, we have only
finitely many words to check. Suppose that every word gives a zero minor
at $x$. Can $x$ still lie in some cluster torus?

In \cite[Section~9.4]{Quan}, I considered the open cell in the upper
triangular Borel subgroup of $\SL_4$. Double reduced words give $8$ of
the $14$ clusters. Some matrices missed by all eight word tori are
covered by one of the other six. Now consider the open double Bruhat
cell in $\SL_3$. Here the words give $34$ of the $50$ clusters
\cite[Figure~8]{FZ99}, \cite[Example~2.18]{BFZ}. We will prove that
the $34$ word tori and the $50$ cluster tori cover exactly the same
matrices.

This leads us to the following question in type~$A$.
\begin{quote}
\itshape For which pairs of permutations does every matrix lying in a
cluster torus already lie in a word torus?
\end{quote}
When one permutation is the identity, or when the two permutations
coincide, the same five forbidden patterns answer this question.
For a pair of Coxeter elements, equality of the two permutations is
necessary and sufficient.

\subsection{Double Bruhat cells and word charts}

Let $G=\SL_n(\C)$, with $n\ge2$. Let $B$ and $B^-$ be the upper and lower triangular Borel subgroups. Their intersection is the diagonal torus $H$. Identify the Weyl group $N_G(H)/H$ with $S_n$. For $u,v\in S_n$, choose representatives $\dot u,\dot v\in N_G(H)$ and set
\[
 X=G^{u,v}=B\dot uB\cap B^-\dot vB^-.
\]
The cell is independent of these choices.

Write $e$ for the identity and $s_k=(k,k+1)$ for a simple transposition. A reduced word is an expression of minimum length in the $s_k$. A double reduced word for $(u,v)$ interleaves a negative reduced word for $u$ and a positive reduced word for $v$. It preserves the order of each word. Let $\Red(u)$ and $\Red(u,v)$ denote the ordinary and double reduced words, respectively.

Fomin and Zelevinsky used minors associated with double reduced words
to test total positivity \cite{FZ99}. Berenstein, Fomin, and Zelevinsky
(BFZ) associated a seed to each such word \cite[Sections~2.2--2.4]{BFZ}.
In type~$A$ the coordinates of a word seed are ordinary minors. The frozen
minors are units on $X$. Mutation replaces one mutable coordinate at a
time \cite{FZI}. All the word seeds belong to the same mutation class up
to relabeling \cite[Remark~2.14]{BFZ}.

BFZ identify $\mathcal O(X)$ with the upper cluster algebra
\cite[Theorem~2.10]{BFZ}. Thus the coordinates of each seed $t$ in this
mutation class are regular on $X$. The open set $T_t$ where all its
mutable coordinates are nonzero is a torus, with coordinate ring the
Laurent polynomial ring in the seed coordinates. We write $T_{\mathbf i}$ for the
word torus of $\mathbf i\in\Red(u,v)$.

\subsection{The two deep loci}

Write the unions of the word tori and of all cluster tori as
\[
 \Urw=\bigcup_{\mathbf i\in\Red(u,v)}T_{\mathbf i},
 \qquad
 \Ufull=\bigcup_{t\text{ in the mutation class}}T_t.
\]
Following \cite[Section~2]{CGSS}, call their complements the \emph{word deep locus} and the \emph{full deep locus}. Equip both with their reduced closed structures. Every word torus belongs to the full atlas, so
\begin{equation}
 \Dfull=X\setminus\Ufull\ \subseteq\ \Drw=X\setminus\Urw.
 \label{eq:basic-inclusion}
\end{equation}
When $\Dfull=\Drw$, we can determine the full deep locus by testing
finitely many lists of minors. To prove strict inclusion, we need a
single matrix at which every word has a zero mutable minor and some
reachable seed has all its mutable coordinates nonzero.

\begin{samepage}
To exclude all words, we group them by their last letter as in the
tracking formula \cite[Theorem~7.2]{Quan}. On $G^{u,e}$ the
Fomin--Zelevinsky twist followed by inversion takes each word torus
to the factorization torus of the same word
(Proposition~\ref{term:tracking}). For each group we identify a minor whose
vanishing excludes every word in the group.
\par\end{samepage}

To cover the same matrix, we have to choose the mutations. Even if only
one coordinate vanishes, mutating it may give another zero. In
Example~\ref{cls:coxeter-example}, mutating a nonzero neighbor first
and then the zero coordinate gives a torus containing the matrix.
Section~\ref{sec:local} explains when we can repeat this operation.

\subsection{Main results}

Write a permutation $w$ in one-line notation. It \emph{contains} a
pattern $\pi\in S_r$ if some $r$ entries of $w$, read from left to
right, have relative order $\pi$. Otherwise $w$ \emph{avoids} $\pi$.
Put
\[
 \mathcal B=\{3412,3421,4231,4312,4321\}.
\]
A Coxeter element is a product of the simple reflections, each used
once. Let $w_0$ be the longest permutation in $S_n$.
Table~\ref{tab:global-results} gives our results.

\begin{table}[!htb]
\centering\small
\begin{tabular}{@{}lll@{}}
\toprule
Cell & When does $\Dfull=\Drw$ hold? & Result\\
\midrule
$G^{w,e}$, $G^{e,w}$, $G^{w,w}$ & Exactly when $w$ avoids $\mathcal B$ & Theorem~\ref{thm:classification}\\[4pt]
$G^{c,d}$, $c,d$ Coxeter & Exactly when $c=d$ & Theorem~\ref{cls:coxeter-equality}\\[4pt]
$G^{w_0,v}$, $G^{u,w_0}$, $n\ge4$ & Never & Theorem~\ref{thm:longest}\\
\bottomrule
\end{tabular}
\par\smallskip
\caption{Equality of the two deep loci. The first criterion applies to each of the three cells separately.}
\label{tab:global-results}
\end{table}

The first row explains both examples. The upper triangular example is
$G^{e,4321}$, and $4321$ is itself forbidden. The open double Bruhat
cell in $\SL_3$ is $G^{321,321}$, and $321$ avoids all five patterns.

The permutations avoiding $\mathcal B$ are precisely the freely braided
permutations with smooth Schubert varieties \cite[Section~5.1]{GL03},
\cite[Theorems~3.2 and~4.2]{GL04}, \cite{LS90}. Avoiding $\mathcal B$ is also equivalent
to avoiding the $N$-pattern $\mathbf{3142}$ of Kitaev and Pyatkin
\cite[Theorem~15]{KP23}. For four entries $a,b,c,d$ in that order,
the inequalities $c<a$, $d<a$ and $d<b$ give exactly the five relative
orders in $\mathcal B$.

\emph{Why do the same five patterns occur?}
Join two values of $w$ if they appear in reverse order. A pattern in
$\mathcal B$ occurs exactly when this inversion graph contains a
four-cycle, possibly with chords (Lemma~\ref{cls:pattern-blocks}).
Section~\ref{cls:sec-products} shows that a suitable cut of the word
splits both atlases into products. When $w$ avoids $\mathcal B$, this
reduces the three comparisons in the first row to $21$ and $321$.

If a forbidden pattern occurs, some factor on at least four coordinates
admits no further cut. On a one-sided cell, the nonunit minors selected
by the last letters cut out the \emph{terminal core}.
Section~\ref{term:sec-coverage} gives conditions under which a reachable
seed torus meets this core. Section~\ref{cls:sec-one-sided-strictness}
verifies them for the factor above. For the diagonal cell,
Section~\ref{sec:diagonal} treats both signs of the last letter.
In both proofs we use the word coordinates of Section~\ref{sec:background}
to locate the zeros and the local mutations of Section~\ref{sec:local}
to remove them.

In Section~\ref{sec:mixed}, Gauss decomposition lets us extend
strict inclusion from $G^{w_0,e}$ to $G^{w_0,v}$ for every $v$ when
$n\ge4$.
For Coxeter pairs the relative order of adjacent simple reflections
matters. Every Coxeter element avoids $\mathcal B$, but two distinct
Coxeter elements give strict inclusion. This leads us to ask in
Section~\ref{sec:conclusions} whether equality can be decided by forbidding
finitely many pairs of patterns read at the same positions in $u$ and $v$.

\section{Word charts and mutation}
\label{sec:background}

We briefly review the BFZ coordinates and the graph test for word coverage. Most of these constructions and propositions are already in \cite{BFZ,CGSS}, we include them here for self-containment and to fix notation.

\subsection{The BFZ coordinates}
We use the matrix cluster variables in this paper. For row and column sets $R,C\subseteq\{1,\ldots,n\}$ of the same size (we assume they are increasingly sorted), let $\Delta_{R,C}$ denote the minor with both sets. Write $I_k=\{1,\ldots,k\}$, and $wI_k$ be its image under $w$. For a double reduced word $\mathbf i\in\Red(u,v)$, the letters $-k$ and $+k$ are elements of $I_n \bigsqcup I_n$, with the former in the first copy and the latter in the second.

The matrix cluster variables of a double Bruhat cell $G^{u,v}$ is given by the algorithm below: we scan a word $\mathbf i\in\Red(u,v)$ from left to right, start from the state$(p,q)=(e,v^{-1})$ and act each letter on to the state until we reach the final state $(u,e)$. A step of label $\pm k$ contributes a matrix variable
\begin{equation}
 x=\Delta_{p'I_k,q'I_k},
 \label{eq:word-label}
\end{equation}
where $(p',q')$ is the present state.

\begin{table}[!htb]
\centering\small
\begin{tabular}{@{}clll@{}}
\toprule
Letter & New state & Length change & Minor read at the destination\\
\midrule
$-k$ & $(ps_k,q)$ & $\ell(p)\mapsto\ell(p)+1$ & $\Delta_{ps_kI_k,qI_k}$\\[3pt]
$+k$ & $(p,qs_k)$ & $\ell(q)\mapsto\ell(q)-1$ & $\Delta_{pI_k,qs_kI_k}$\\
\bottomrule
\end{tabular}
\caption{The two types of steps in a double-word scan.}
\label{tab:word-scan}
\end{table}

Also, for each label $k$, we have a frozen matrix variable $\Delta_{I_k,v^{-1}I_k}$. The last genuine occurrence of each letter up to $\pm 1$ also gives a frozen variable. Other variables are all mutable \cite[Definitions~2.2--2.3]{BFZ}.

Let $\ell(w)$ be the reduced-word length of $w$, and let $\Supp(w)$ be the set of letters in a reduced word in $S_n$. This set is independent of the word. Let
\[
 I=\Supp(u)\cup\Supp(v),\qquad b=n-|I|,\qquad
 m=\ell(u)+\ell(v)-|I|.
\]
Then a seed has $m$ mutable coordinates and $n-1+|I|$ frozen coordinates. Join $i$ and $i+1$ whenever $i\in I$. The connected components of the resulting graph on $\{1,\ldots,n\}$ are consecutive intervals, which we call the \emph{standard Levi blocks}. Each letter outside $I$ separates matrices inside the cell into blocks. Thus there are $b$ blocks. The cell is smooth and irreducible, of dimension $n-1+\ell(u)+\ell(v)$ \cite{FZ99}. 

The extended exchange matrix $\widetilde B=(b_{ri})$ has one row per coordinate and one column per mutable coordinate. Mutation at $i$ replaces $x_i$ with $x_i'$ through
\begin{equation}
 x_i x_i'=\prod_r x_r^{[b_{ri}]_+}+\prod_r x_r^{[-b_{ri}]_+},
 \qquad [a]_+=\max(a,0).
 \label{eq:exchange}
\end{equation}
The principal matrix $B$ restricts both indices to mutable occurrences and is skew-symmetric. We can use a quiver to visualize the exchange relations. Later we will see that consecutive occurrences of one label give horizontal edges. Intervals on adjacent labels give inclined edges according to \eqref{mix:horizontal-rule}--\eqref{mix:inclined-rule}.

\subsection{General BFZ arrow rules}
\label{bg:bfz-arrow-rules}

The following rule computes the extended exchange matrix for any double reduced word. Write $\mathbf i=(i_1,\ldots,i_\ell)$, where $\ell=\ell(u)+\ell(v)$ and each label $|i_k|$ lies in $\{1,\ldots,n-1\}$. Adjoin one artificial index $-j$ for each label $j$, and put
\[
 \widehat I=\{-(n-1),\ldots,-1\}\cup\{1,\ldots,\ell\},
 \qquad i_{-j}=-j,\qquad \epsilon_k=\operatorname{sgn}(i_k).
\]
The order on $\widehat I$ is the usual integer order. Its indices are the rows of $\widetilde B$; the artificial row $-j$ carries the frozen minor $\Delta_{I_j,v^{-1}I_j}$ defined above.

For $k\in\widehat I$, let $k^+$ be the least index greater than $k$ with the same label $|i_k|$. Set $k^+=\ell+1$ if there is no such index. For a genuine position $1\le k\le\ell$, let $k^-$ be the greatest earlier index with that label; at a first occurrence it is the artificial index $-|i_k|$. A position is mutable exactly when $1\le k<k^+\le\ell$. The artificial indices and final genuine occurrences are frozen.

For $k<l$ in $\widehat I$ with at least one mutable endpoint, the type-$A$ BFZ edge tests are \cite[Definitions~2.2--2.3]{BFZ}
\begin{align}
 l=k^+
 &\qquad\text{(horizontal)},\label{mix:horizontal-rule}\\
 \bigl|\,|i_k|-|i_l|\,\bigr|=1,\quad
 \left\{\begin{array}{ll}
 l<k^+<l^+, & \epsilon_l=\epsilon_{k^+},\quad\text{or}\\
 l<l^+<k^+, & \epsilon_l=-\epsilon_{l^+}
 \end{array}\right.
 &\qquad\text{(inclined)}.\label{mix:inclined-rule}
\end{align}
Every successor whose sign appears in these tests is a genuine position, by the strict inequalities. Define $\sigma_{kl}$ to be $\epsilon_l$ for a horizontal edge, $-\epsilon_l$ for an inclined edge, and $0$ when neither test holds. The entries are
\[
 b_{kl}=\sigma_{kl}\quad\text{if $l$ is mutable},\qquad
 b_{lk}=-\sigma_{kl}\quad\text{if $k$ is mutable}.
\]
The diagonal entry in each mutable column is zero. Orient the edge $k\to l$ if $\sigma_{kl}=1$ and $l\to k$ if $\sigma_{kl}=-1$. On mutable vertices this is the convention $k\to l$ when $b_{kl}>0$. Every edge has weight $1$ in these word seeds. The principal quiver keeps only mutable endpoints; the extended matrix also retains the rows at frozen endpoints. Sections~\ref{sec:terminal} and~\ref{sec:diagonal} use these interval tests to identify the incidences at zero coordinates. The proof of Proposition~\ref{mix:gauss-coverage} applies them to the two parts of a separated word.

\begin{lemma}[Transpose of the two atlases]
\label{lem:transpose-atlases}
Transpose identifies $G^{u,v}$ with $G^{v^{-1},u^{-1}}$, carrying the word and full covered open sets, and hence their complements, to the corresponding sets in the target cell.
\end{lemma}

\begin{proof}
Transpose exchanges $B$ and $B^-$, hence identifies $G^{u,v}$ with $G^{v^{-1},u^{-1}}$. For a double reduced word $\mathbf i=(i_1,\ldots,i_m)$, set $\mathbf i^\vee=(-i_m,\ldots,-i_1)$. The identity
\[
  \Delta_{I,J}(g^T)=\Delta_{J,I}(g)
\]
and the BFZ exchange rule identify the seed for $\mathbf i$ with that for $\mathbf i^\vee$, up to relabeling. Thus transpose preserves the word covered opens. Since this seed identification commutes with mutation, it also preserves the full covered opens, and therefore their complements.
\end{proof}
\subsection{A test for word coverage}

A matrix belongs to $\Urw$ if and only if some double reduced word has all its minor variables nonzero. We will test this condition by a path search.

Form a directed graph with vertices $(p,q)$ satisfying $p\le_R u$ and $q\le_R v^{-1}$ in right weak order. Its edges are the actions by letters in Table~\ref{tab:word-scan} that satisfy the length conditions and stay in this vertex set. Label each edge by the minor contributed by that step. The graph is acyclic, since $\ell(p)-\ell(q)$ increases along every edge.

Paths from $(e,v^{-1})$ to $(u,e)$ correspond exactly to double reduced words for $(u,v)$: the negative steps form a reduced word for $u$, the positive steps form a reduced word for $v$, and their order specifies the interleaving. Different prefixes reaching the same state share all possible continuations.

At $g\in X$, delete every edge whose minor vanishes at $g$. Since the artificial and terminal coordinates are frozen units,
\[
  g\in\Urw
  \quad\Longleftrightarrow\quad
  \text{a path from $(e,v^{-1})$ to $(u,e)$ survives}.
\]
Thus the surviving path, when one exists, also gives a word chart containing $g$.

To compare the word and full atlases, write $\Drw=\bigcup_{a=1}^s C_a$ for the irreducible decomposition. Since $\Dfull\subseteq\Drw$ is closed,
\begin{equation}
  \Dfull=\Drw
  \quad\Longleftrightarrow\quad
  \eta_{C_a}\in\Dfull
  \text{ for every }a,
  \label{eq:generic-reduction}
\end{equation}
where $\eta_{C_a}$ denotes the generic point of $C_a$. A reachable seed torus meeting $C_a$ covers an open dense subset of it and therefore proves strict inclusion. More generally, any point in $\Drw\cap\Ufull$ suffices.

\subsection{A lower unipotent cell in \texorpdfstring{$\SL_3$}{SL(3)}}

In this example both atlases can be listed explicitly. Let $N^-$ be the lower unitriangular subgroup. For $u=321$, the slice $N^-\cap G^{u,e}$ consists of
\[
  L=\begin{pmatrix}
    1&0&0\\
    a&1&0\\
    b&c&1
  \end{pmatrix},
  \qquad b\ne0,\quad ac-b\ne0.
\]
The two reduced words give
\[
\begin{array}{c|c|c}
  \text{Word}
  & \text{Mutable coordinate}
  & \text{Covered open}\\ \hline
  121 & a & \{a\ne0\}\\
  212 & c & \{c\ne0\}
\end{array}
\]
and the exchange relation is
\[
  ac=b+(ac-b).
\]
Both summands are frozen units. Mutation exchanges $a$ and $c$, so these two seeds exhaust the mutation class. Consequently, on this slice,
\[
  \Urw=\Ufull=\{a\ne0\}\cup\{c\ne0\},
  \qquad
  \Drw=\Dfull=V(a,c).
\]
The deep locus consists of $a=c=0$ with $b\ne0$ and has codimension two. Section~\ref{sec:terminal} recovers $a$ and $c$ as the terminal minors associated with the two possible last letters.

\section{Zeros and mutation}
\label{sec:local}

We will develop a method to recognize a full deep point $g\in\Dfull$. We will define the dilation torus action onto the cluster coordinate, and a nontrivial dilation stabilizer excludes a point from every seed torus.

We can compute stabilizer from the matrix support and, when the seed zeros are independent, from their exchange relations. For forest or cactus incidence graphs with edge weights $\pm1$, a trivial stabilizer yields a mutation sequence reaching a torus containing the point.

\subsection{The dilation torus}

First we are going to find some stablizers as kernel of the action of the dilation torus. For diagonal matrices $h_1=\diag(a_1,\ldots,a_n)$ and $h_2=\diag(c_1,\ldots,c_n)$, the action $g\mapsto h_1gh_2^{-1}$ is a multiplication on $\Delta_{R,C}(g)$ by $\prod_{r\in R}a_r/\prod_{s\in C}c_s$. In particular, each cluster coordinate function scales by a character. 

For a seed with $m$ mutable and $f$ frozen coordinates, the cluster dilation group is defined as all toric dilations compatible with the mutation rules. It is the kernel of the monomial map
\[
 \Dil=\ker\!\left((\GG)^{m+f}\longrightarrow(\GG)^m,
 (t_r)\longmapsto(\prod_r t_r^{b_{ri}})_i\right),
\]
which acts freely on every seed torus \cite[Lemmas~2.14 and~2.16]{CGSS}. The condition $$\prod_r t_r^{b_{ri}}=1$$ for all $i$ makes sure that new variables after mutation are also acted by a character.

On our example of double Bruhat cell, given a BFZ word seed, the rows indexed by the predecessors $k^-$ of the mutable positions form a triangular $m\times m$ submatrix with diagonal entries $\pm1$ \cite[Proposition~2.6]{BFZ}. Its determinant is therefore $\pm1$, so the rows of $\widetilde B$ generate $\Z^m$. This property, called \emph{really full rank}, is preserved by mutation \cite[Definition~2.6]{CGSS}. Consequently, an invertible monomial change of coordinates turns the defining map of $\Dil$ into a coordinate projection $$(\GG)^{m+f}\to(\GG)^m.$$ 

Hence we prove the torus structure that $\Dil\simeq(\GG)^f$, where $f=n-1+|I|$. We now describe the stabilizer for a point $g\in X$. Let $\Gamma(g)$ be the bipartite graph consist of row vertices $r_a$, column vertices $c_b$, and edges $r_ac_b$ whenever $g_{ab}\ne0$. Denote its number of components by $q(g)$.

\begin{proposition}[Support stabilizer]
\label{prop:support-stabilizer}
On a double Bruhat cell, the dilation torus is the effective image of the action $(h_1,h_2)g=h_1gh_2^{-1}$. All the point stabilizers are connected, and
\begin{equation}
 \Stab_{\Dil}(g)\simeq(\GG)^{q(g)-b}.
 \label{eq:support-stabilizer}
\end{equation}
In particular $q(g)>b$ implies $g\in\Dfull$.
\end{proposition}

\begin{proof}
Write $h_1=\operatorname{diag}(r_i)$ and $h_2=\operatorname{diag}(c_j)$. Then
\[
  h_1gh_2^{-1}=g
  \quad\Longleftrightarrow\quad
  r_i=c_j\ \text{ whenever }g_{ij}\ne0.
\]
Thus the row and column scalars are constant on each connected component of $\Gamma(g)$. Since $g$ is invertible, its support has a perfect matching given by a term of determinant, so each component contains equally many rows and columns. If these numbers are $d_1,\ldots,d_q$, where $q=q(g)$, the stabilizer in $H\times H$ is
\[
  K_g=\left\{(t_1,\ldots,t_q)\in(\GG)^q:
             \prod_{a=1}^q t_a^{d_a}=1\right\}.
\]

The cell lies in the standard Levi with block sizes $N_1,\ldots,N_b$. Its generic support is connected within each block: the root-factorization coordinates \cite{FZ99} make all diagonal entries and an adjacent entry for every label in $I$ generically nonzero.

Consequently, the kernel on the whole cell is
\[
  K_X=\left\{(s_1,\ldots,s_b)\in(\GG)^b:
             \prod_{\beta=1}^b s_\beta^{N_\beta}=1\right\},
\]
embedded in $K_g$ by assigning the same scalar to components within a standard block.

It remains to compute $K_g/K_X$. Let $\pi:\Z^q\to\Z^b$ sum coordinates within each standard block. For $d=(d_a)$ and $N=(N_\beta)$, we have $\pi(d)=N$, and
\[
  X^*(K_g/K_X)
  =\ker\bigl(\Z^q/\Z d\longrightarrow\Z^b/\Z N\bigr)
  \simeq\ker\pi
  \simeq\Z^{q-b}.
\]
For arbitrary $v$ such that $\pi(v)=kN$, subtracting $kd$ gives the unique representative of its class in $\ker\pi$. Hence the effective stabilizer is connected and isomorphic to $(\GG)^{q-b}$.

Finally, homogeneity places the effective diagonal action inside $\Dil$. Its dimension is $2(n-1)-(b-1)=f=\dim\Dil$, so it equals $\Dil$. Since $\Dil$ acts freely on every seed torus, a point with $q(g)>b$ belongs to none of them and therefore lies in $\Dfull$.
\end{proof}

For example, take $u=v=s_1$ in $\SL_2$, so $b=1$. In the graph below, circles are rows, boxes are columns, and the dashed edge occurs exactly when $d\ne0$.
\[
 g(d)=\begin{pmatrix}0&1\\-1&d\end{pmatrix}
 \qquad
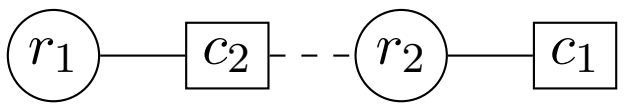
 \begin{tikzpicture}[baseline=-.6ex,x=1.15cm,
   row/.style={circle,draw,inner sep=2pt},
   col/.style={rectangle,draw,inner sep=3pt}]
 \node[row] (r1) at (0,0) {$r_1$};
 \node[col] (c2) at (1,0) {$c_2$};
 \node[row] (r2) at (2,0) {$r_2$};
 \node[col] (c1) at (3,0) {$c_1$};
 \draw (r1)--(c2) (r2)--(c1);
 \draw[dashed] (c2)--(r2);
 \end{tikzpicture}
\]
At $d=0$ there are two components and the effective stabilizer is $\GG$. At $d=1$ the graph is connected and the stabilizer is trivial. This gives a one-dimensional family of points in $\Dfull$.

\begin{corollary}[Saturation of the principal lattice]
\label{cor:principal-saturated}
For every BFZ principal exchange matrix $B$, all its nonzero Smith invariants are $1$. More precisely,
\[
 \dim\ker\operatorname{mult}(B^{\mathsf T})=c(v^{-1}u)-b,
\]
where $\operatorname{mult}(B^{\mathsf T})$ is the monomial map of tori with exponent matrix $B^{\mathsf T}$, its kernel is connected, and $c$ counts the number of permutation cycles.
\end{corollary}
\begin{proof}
Set the frozen scaling factors equal to $1$. Invariance of the artificial frozen minors $\Delta_{I_i,v^{-1}I_i}$ gives $h_1=v(h_2)$. Invariance of the terminal frozen minors $\Delta_{uI_i,I_i}$ gives $h_1=u(h_2)$. Thus the subgroup is $H^{v^{-1}u}/K_X$. A fixed diagonal has one scalar on each cycle of $v^{-1}u$. Every cycle lies in a standard block. The preceding character-group calculation, with cycle lengths in place of $d_a$, gives the free lattice $\Z^{c(v^{-1}u)-b}$. In seed coordinates the same subgroup is $\ker\operatorname{mult}(B^{\mathsf T})$, whose character group is $\coker B$. Freeness gives the stated Smith invariants. Mutation acts on $B$ by unimodular left and right factors, so it preserves these invariants.
\end{proof}

\subsection{Independent zero calculations}

Suppose a seed coordinate vanishes at $p$. If its mutation partner is nonzero, one mutation removes that zero. The remaining difficulty is a \emph{double zero}, where both partners vanish. When the zero vertices are pairwise nonadjacent, we can isolate these pairs and understand their stabilizer and codimension. 

Partition the mutable indices as
\[
 Z=\{i:x_i(p)=0\},\qquad J=\{j:x_j(p)\ne0\},
\]
and assume that $Z$ is independent in the principal quiver. For $i\in Z$, let $x_i'$ be the mutation partner and put
\[
 E=\{i\in Z:x_i'(p)=0\},\qquad
 R_0=\C[x_j^{\pm1}:j\in J,f_1^{\pm1},\ldots,f_f^{\pm1}].
\]
The point $p$ may also be a geometric generic point. Independence means that each exchange relation $x_ix_i'=P_i$ has $P_i\in R_0$: its right-hand side involves only coordinates that are nonzero at $p$.

\begin{lemma}[Isolated localization]
\label{lem:isolated-localization}
On the open where the coordinates in $J$ are invertible, the coordinate algebra is
\begin{equation}
 R_0[x_i,x_i':i\in Z]/(x_ix_i'-P_i:i\in Z).
 \label{eq:isolated-model}
\end{equation}
The stabilizer at $p$ is
\begin{equation}
 \Stab_{\Dil}(p)=
 \ker\!\left(
 (\GG)^E\longrightarrow(\GG)^J,\quad
 (t_i)\longmapsto
 \left(\prod_{i\in E}t_i^{b_{ij}}\right)_{j\in J}
 \right).
 \label{eq:incidence-kernel}
\end{equation}
\end{lemma}

\begin{proof}
We first identify the coordinate ring near $p$. Restrict to the open where all $x_j$ with $j\in J$ are nonzero, and freeze these coordinates. Since the vertices in $Z$ are pairwise nonadjacent, each remaining exchange has the form
\[
 x_ix_i'=P_i,\qquad P_i\in R_0,
\]
and these mutations commute.

Let $A_{\rm fr}$ and $U_{\rm fr}$ denote the cluster and upper algebras of this frozen pattern. Its seeds independently choose one coordinate from each pair $(x_i,x_i')$, so $U_{\rm fr}$ is the intersection of the resulting $2^{|Z|}$ Laurent rings. To compute this intersection, write an element of the initial Laurent ring as
\[
 F=\sum_\alpha c_\alpha x^\alpha,\qquad c_\alpha\in R_0.
\]
For each $\alpha$, switch all indices with $\alpha_i<0$. Since $x_i^{-a}=(x_i')^a/P_i^a$, membership in that Laurent ring requires
\[
 \prod_{\alpha_i<0}P_i^{-\alpha_i}\mid c_\alpha.
\]
Conversely, these divisibilities express every term using $x_i$ for positive exponents and $x_i'$ for negative exponents. Thus the intersection is generated by $R_0$ and the pairs $x_i,x_i'$. The relations $x_ix_i'=P_i$ reduce each monomial to one using at most one member of each pair. These reduced monomials are linearly independent over $R_0$. Hence
\[
 A_{\rm fr}=U_{\rm fr}
 =R_0[x_i,x_i':i\in Z]/(x_ix_i'-P_i:i\in Z).
\]
To identify this ring with the required open subset of $X$, put $U=\mathcal O(X)$. The frozen generators belong to $U[x_j^{-1}:j\in J]$, while every frozen Laurent ring contains this localization. Therefore
\[
 A_{\rm fr}\subseteq U[x_j^{-1}:j\in J]
 \subseteq U_{\rm fr}=A_{\rm fr},
\]
proving \eqref{eq:isolated-model}.

Now let a dilation fix $p$. Every coordinate of $R_0$ has nonzero value at $p$, so its scaling factor must be $1$. The dilation therefore fixes each $P_i$ and acts on the remaining pairs by
\[
 (x_i,x_i')\longmapsto(t_ix_i,t_i^{-1}x_i').
\]
For $i\in Z\setminus E$, the nonzero value of $x_i'(p)$ forces $t_i=1$. For $i\in E$, both values vanish, so fixing the pair imposes no further condition on $t_i$.

The remaining variables must still satisfy the dilation equations. Those at the columns in $Z$ hold automatically, since there are no arrows between vertices of $Z$. Those at the columns in $J$ become
\[
 \prod_{i\in E}t_i^{b_{ij}}=1
 \qquad(j\in J).
\]
Conversely, any solution defines a dilation fixing the values of every generator in \eqref{eq:isolated-model}, and hence fixing $p$. This proves \eqref{eq:incidence-kernel}.
\end{proof}

Double zeros will supply the unknown scaling factors, and their incidences with nonzero mutable coordinates supply the equations. We record these incidences in
\[
 M_E=(b_{ij})_{j\in J,\ i\in E}.
\]
We next count the codimension of the same zero pattern.

\begin{lemma}[Independent-zero strata]
\label{lem:independent-strata}
The stratum with exactly the zeros $Z$ and double zeros $E\subseteq Z$ is a nonempty torus of codimension $|Z|+|E|$. Hence a codimension-$c$ irreducible subvariety with this generic pattern satisfies
\begin{equation}
 |Z|+|E|\le c.
 \label{eq:zero-codimension}
\end{equation}
\end{lemma}

\begin{proof}
Write $P_i=M_i^-(1+Y_i)$. Setting $x_i=0$ forces $Y_i=-1$. These impose $|Z|$ independent conditions on the unit coordinates: the rows of $\widetilde B$ generate $\Z^m$, and independence of $Z$ implies that the unit rows alone generate $\Z^Z$ after restriction to these columns. The resulting monomial map is therefore split surjective, so its fiber over $(-1,\ldots,-1)$ is a nonempty torus of dimension $|J|+f-|Z|$.

On this fiber the partners $x_i'$ are free. Exactly $|Z|-|E|$ of them must be nonzero, and the others must vanish. The stratum consequently has dimension
\[
 (|J|+f-|Z|)+(|Z|-|E|)
 =\dim X-|Z|-|E|.
\]
A subvariety with this generic pattern has dimension at most that of the stratum, proving the inequality.
\end{proof}

\subsection{Regular two-step repair, and the local forest and cactus}

The following result gives a local criterion for the absence of mysterious points, together with an new found explicit mutation bound. It uses the two-step repair of \cite[Section~3.3]{NS}, with hypotheses on the double-zero incidence graph rather than on the entire mutable quiver. 

An ordinary zero disappears after one mutation. To remove a double zero, we first mutate a \emph{private unit neighbor}: a nonzero mutable coordinate joined to that zero by one arrow and to no other zero. Later we will discuss about forest and cactus incidence graphs, which guarantee the existence of such a neighbor.

\begin{figure}[!htb]
\centering
\begin{tikzpicture}[x=1cm,y=1cm,every node/.style={font=\small},
 zero/.style={draw,circle,inner sep=2pt},
 unit/.style={draw,rectangle,inner sep=4pt}]
\node[zero] (x) at (0,0) {$x=0$};
\node[unit] (y) at (0,-1.1) {$y=-1$};
\node[zero] (xx) at (4,0) {$x=0$};
\node[unit] (yy) at (4,-1.1) {$y'=-1$};
\node[unit] (z) at (8,0) {$z=-1$};
\node[unit] (yyy) at (8,-1.1) {$y'=-1$};
\draw (x)--(y) (xx)--(yy) (z)--(yyy);
\draw[->,>=stealth] (.8,-.5)--node[above] {$\mu_y$}
 node[below] {$yy'=1+x$} (3.2,-.5);
\draw[->,>=stealth] (4.8,-.5)--node[above] {$\mu_x$}
 node[below] {$yz=1+x'$} (7.2,-.5);
\end{tikzpicture}
\caption{A two-step repair. A circle marks a zero, a box marks a unit, and a vertical line joins neighbors. The equations under the arrows give the new values. At the second step the exchange $xz=1+y'$ specializes to $0=0$.}
\label{fig:local-two-step}
\end{figure}
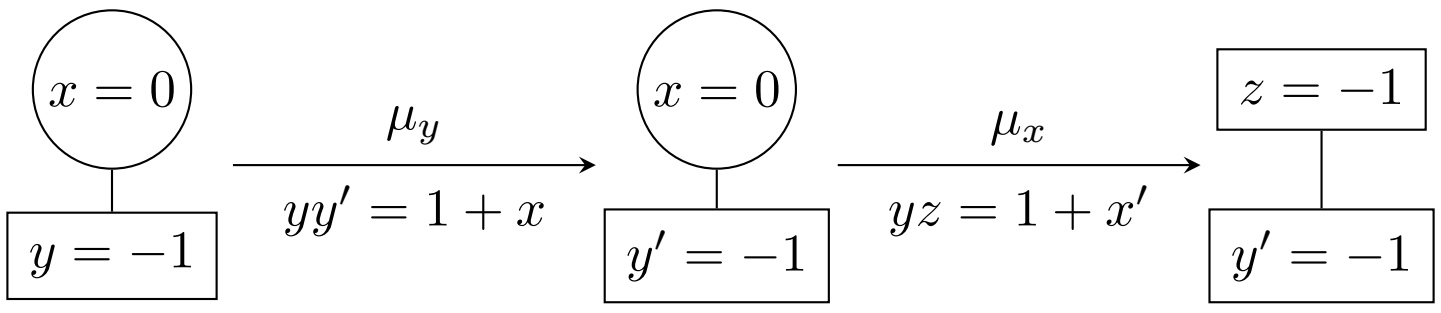

Write the exchanges, up to reversing all matrix signs, as
\[
 xx'=A+By,\qquad yy'=Cx+D,
\]
where $A,B,C,D$ are monomials in coordinates nonzero at $p$. Mutating at $y$ and then $x$ gives a coordinate $z$ satisfying
\[
 xz=(A/G)y'+BD/G,\qquad G=\gcd(A,D).
\]
Substitution gives $Gxyz=x(AC+Dx')$. Cancelling $x$ in the function field yields the regular identity
\begin{equation}
 Gyz=AC+Dx'.
 \label{eq:regular-repair}
\end{equation}
At a double zero,
\[
 y'(p)=D(p)/y(p)\ne0,\qquad
 z(p)=A(p)C(p)/(G(p)y(p))\ne0.
\]
Thus two mutations remove the zero. Figure~\ref{fig:local-two-step} shows the case $A=B=C=D=G=1$.

Every other zero's exchange row and partner keeps unchanged, so this repair can be repeated \cite[Section~3.3]{NS}. The following graph argument ensures that a private neighbor exists at each step.

\begin{theorem}[Local forest and cactus peeling]
\label{thm:local-peeling}
Suppose $Z$ is independent and the bipartite support graph of matrix $M_E$ is a forest or a cactus, with nonzero entries $\pm1$. Here a cactus is a graph whose distinct simple cycles share at most one vertex. Then
\begin{equation}
 p\in\Dfull
 \quad\Longleftrightarrow\quad
 \Stab_{\Dil}(p)\ne1
 \quad\Longleftrightarrow\quad q(p)>b.
 \label{eq:peeling-equivalence}
\end{equation}
If the stabilizer is trivial, at most $|Z|+|E|$ mutations reach a seed torus containing $p$. For a forest, the deep-locus condition is also equivalent to $\rk_{\mathbb Q}M_E<|E|$.
\end{theorem}

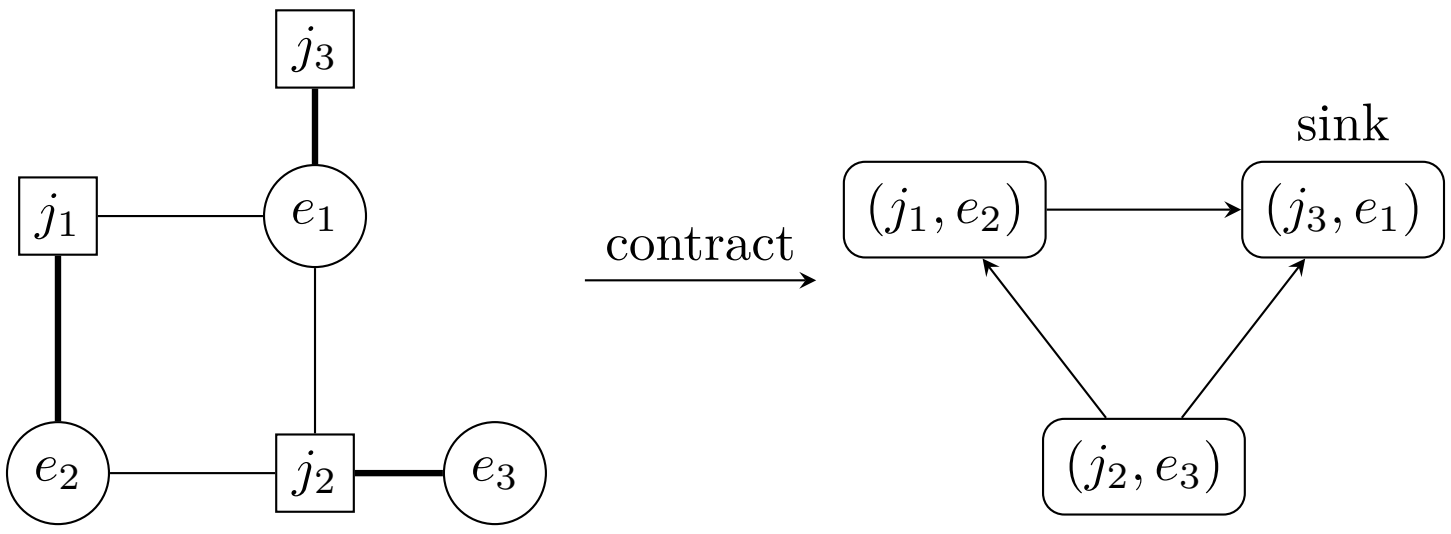
\begin{figure}[!htb]
\centering
\begin{tikzpicture}[scale=.85,every node/.style={font=\small},
 unit/.style={draw,rectangle,fill=white,inner sep=3pt},
 zero/.style={draw,circle,fill=white,inner sep=3pt}]
\node[unit] (j1) at (0,1) {$j_1$};
\node[zero] (e1) at (2,1) {$e_1$};
\node[unit] (j2) at (2,-1) {$j_2$};
\node[zero] (e2) at (0,-1) {$e_2$};
\node[unit] (j3) at (2,2.3) {$j_3$};
\node[zero] (e3) at (3.4,-1) {$e_3$};
\draw (j1)--(e1)--(j2)--(e2);
\draw[very thick] (j1)--(e2) (j3)--(e1) (j2)--(e3);
\draw[->,>=stealth]
 (4.1,.5)--node[above] {contract}(5.9,.5);
\node[draw,rounded corners,inner sep=4pt]
 (p2) at (6.9,1.05) {$(j_1,e_2)$};
\node[draw,rounded corners,inner sep=4pt]
 (p1) at (10,1.05) {$(j_3,e_1)$};
\node[draw,rounded corners,inner sep=4pt]
 (p3) at (8.45,-.95) {$(j_2,e_3)$};
\draw[->,>=stealth] (p2)--(p1);
\draw[->,>=stealth] (p3)--(p1);
\draw[->,>=stealth] (p3)--(p2);
\node[above] at (p1.north) {sink};
\end{tikzpicture}
\caption{Finding a private unit in a cactus. On the left, boxes are units, circles are double zeros, and an edge is a nonzero matrix entry. Thick edges form the unique matching. On the right, each arrow runs from the pair of its unit endpoint to the pair of its zero endpoint.}
\label{fig:cactus-matching-contraction}
\end{figure}

\begin{proof}
By Proposition~\ref{prop:support-stabilizer}, a point with nontrivial stabilizer is deep. Assume it is trivial. First remove the ordinary zeros by one mutation each. The remaining zeros are double, and also isolated from other zeros. 

\emph{Forest.} Since the graph is acyclic, every square submatrix has at most one perfect matching, so every nonzero minor is $\pm1$. A trivial stabilizer is equivalent to a trivial monomial kernel, and thus a full column rank. In a component with unit vertices $J_0$ and zero vertices $E_0$, this gives $|J_0|\ge|E_0|$. If there were no unit leaf, then
\[
 2|J_0|\le\#\mathrm{edges}=|J_0|+|E_0|-1,
\]
a contradiction. A unit leaf gives a private neighbor.

\emph{Cactus.} Triviality of the monomial kernel implies that the maximal minors of $M_E$ have greatest common divisor $1$, otherwise the quotient has nontrivial torsion. Choose an odd maximal minor, which corresponds to a graph with odd many perfect matchings. Since the distinction between  $2$ matchings are disjoint cycles, switching these cycles gives all $2^s$ perfect matchings, where $s$ is the number of cycles. Oddness forces $s=0$, so the matching is unique.

Contract the edges of pairing and direct each remaining edge from its unit pair to its zero pair. A directed cycle would give an alternating cycle, so there is a sink. Its unit has only the matching edge and is therefore private, since every column of zero was retained. Figure~\ref{fig:cactus-matching-contraction} illustrates this construction.

\emph{Iteration.} Apply the two-step repair at the private neighbor. Both new coordinates are units with no edges to the remaining zeros. The other exchange rows and partners are unchanged, and the remaining incidence graph is a subgraph of the old one. The stabilizer remains trivial, so the argument repeats until all coordinates are nonzero. The total number of mutations is at most
\[
 |Z\setminus E|+2|E|=|Z|+|E|.
\]
The support-stabilizer formula completes \eqref{eq:peeling-equivalence}.
\end{proof}

For example, take rows $j_1,j_2,j_3$ and columns $e_1,e_2,e_3$ in
\[
 M_E=
 \begin{pmatrix}
 1&1&0\\
 1&1&1\\
 1&0&0
 \end{pmatrix},
 \qquad \det M_E=1.
\]
The leaves force the matching edges $j_3e_1$ and $j_2e_3$, leaving $j_1e_2$. Removing the sink pair $(j_3,e_1)$ leaves the path $j_1-e_2-j_2-e_3$; the next repairs use $(j_1,e_2)$ and $(j_2,e_3)$.

\subsection{Mutation radius for a forest seed}

For reachable seeds $s$ and $t$, their mutation distance $\operatorname{dist}(s,t)$ is the minimum length of a mutation sequence taking $s$ to $t$. For a point $p\in\Ufull$, define its mutation length from $s$ by
\[
  \ell_s(p)=\min_{t:\,p\in T_t}\operatorname{dist}(s,t).
\]
Thus $\ell_s(p)$ is the minimal mutation length needed to obtain a seed whose coordinates are all nonzero at $p$. Set $\ell_s(p)=\infty$ for $p\in\Dfull$.

\begin{lemma}
\label{cor:forest-radius}
Let $s$ be a reachable seed whose principal quiver, after forgetting arrow directions, is a simple forest with $m$ vertices. Then
\[
  \Ufull=\bigcup_{\operatorname{dist}(s,t)\le m}T_t,
\]
where $\operatorname{dist}(s,t)$ is the minimum number of mutations from $s$ to $t$. Moreover,
\[
  p\in\Dfull
  \quad\Longleftrightarrow\quad
  \Stab_{\Dil}(p)\ne1.
\]
If a word seed is connected to $s$ by $L$ mutations, the corresponding coverage radius from that word seed is at most $L+m$.
\end{lemma}

\begin{proof}
We first show that the zero set $Z$ is independent at every point. Otherwise, the subgraph induced by $Z$ is a forest, which has a tree component containing an edge. Choose a leaf $i$ of this component. Since $i$ has exactly one zero neighbor, one monomial in the mutation relation vanishes and the other is nonzero. This contradicts $x_i(p)x_i'(p)=0$.

Now suppose that $\Stab_{\Dil}(p)=1$, we will prove its in some $T_t$. The support graph of $M_E$ is a subgraph of the original forest. By the forest calculation above, $M_E$ has full column rank. Its columns correspond to the double zeros $E$, and its rows to the $m-|Z|$ nonzero mutable coordinates. Hence
\[
  |E|\le m-|Z|.
\]
Theorem~\ref{thm:local-peeling} therefore reaches a seed torus containing $p$ in at most
\[
  |Z|+|E|\le m
\]
mutations.

Conversely, every point in a seed torus has trivial dilation stabilizer. Thus the seed tori within distance $m$ cover exactly the points with trivial stabilizer, proving both directions. 
\end{proof}

Neville and Simental prove the qualitative statement for trees \cite[Theorem~3.1]{NS}. The bound above also controls the number of mutations.

The radius $m$ is sharp. In the example $u=v=s_1s_3\cdots s_{2m-1}$ in $S_{2m}$ and let
\[
  p=\operatorname{diag}
  \left(
    \begin{pmatrix}0&1\\-1&1\end{pmatrix},
    \ldots,
    \begin{pmatrix}0&1\\-1&1\end{pmatrix}
  \right)
\]
,we choose the word whose mutable coordinates are the upper-left entries of these blocks. All these coordinates vanish at $p$, while their mutation partners are the lower-right entries equal to $1$. Mutable vertices are isolated, so each must be mutated at least once.

\section{Terminal core and one-sided strictnessa}
\label{sec:terminal}

This chapter we focus on the one-side reduced words. The common zero set of the nonunit terminal minors is the \emph{terminal core}. We identify the zero mutable coordinates of each word seed as the generic point of the core and show that their incidences form a forest. Proposition~\ref{thm:terminal-coverage} then gives coverage when the Schubert support graph is connected and there is one standard Levi block. We will show from these geometry the coverage of the terminal core in the full seed torus later.

Fix $u\in S_n$ and put $N_u^-=N^-\cap B\dot uB$. Every $g\in G^{u,e}$ factors uniquely as $g=Lh$ with $L\in N_u^-$ and $h\in H$. Every word or full chart open in $G^{u,e}=N_u^-\times H$ is its restriction to $N_u^-$ times $H$. We use the slice with the BFZ frozen minors inverted \cite[Section~2.4]{BFZ}.

\subsection{Schubert coordinates, Terminal equations}

We will use Schubert coordinates to turn the terminal equations into independent coordinate vanishings. A matching argument checks that their intersection meets the Gaussian open, giving the nonemptiness and geometry of every allowed cut. After this construction, a determinant identity provides a complementary local operation to impose one terminal equation while preserving the others.

Write $[k]=\{1,\ldots,k\}$ and $[k]'=s_k [k]$. For every $1\le k<n$, define the frozen flag minor
\[
 F_k(L)=\Delta_{u[k],[k]}(L).
\]
which are units on $N_u^-$. Set $F_0=F_n=1$. For $k\in D_R(u)=\{k:u(k)>u(k+1)\}$, define
\begin{equation}
 \begin{aligned}
 A_k(L)&=\Delta_{us_k[k],[k]}(L),\\
 C_k(L)&=\Delta_{us_k[k],[k]'}(L),\qquad
 G_k(L)=\Delta_{u[k],[k]'}(L).
 \end{aligned}
 \label{term:minors}
\end{equation}

Let $\mathcal N(u)$ be the space of upper unitriangular matrices $Q$ with independent coordinate $Q_{rs}$ at each position
\begin{equation}
 r<s,\qquad u^{-1}(r)>u^{-1}(s),
 \label{term:schubert-positions}
\end{equation}
and zero at every other strictly upper entry. These positions are closed under composition. Column elimination writes each flag of the Schubert cell uniquely as $Q\dot u B$. Let $\mathcal N(u)^\circ$ be the open where every leading principal minor of $Q\dot u$ is nonzero. On this open the flag lies in the opposite big cell. Gaussian decomposition
\begin{equation}
 Q\dot u = LDU
 \label{term:gaussian}
\end{equation}
identifies $Q\in\mathcal N(u)^\circ$ with $L\in N_u^-$ as representative of flags. Here $D$ is diagonal and $U$ is upper unitriangular, which won't affect the identification as flag.

Since ratio of first-$k$-column minors are well-defined functions on the flag space, taking its value on $Q\dot{u}$ and $L$ gives
\begin{equation}
 \frac{\Delta_{R,[k]}(L)}{F_k(L)}
 =\Delta_{R,u[k]}(Q),\qquad |R|=k.
 \label{term:flag-ratio}
\end{equation}
For a right descent $k$ the ratio gives a single coordinate up to sign,
\begin{equation}
 \frac{A_k}{F_k}=\epsilon_kQ_{u(k+1),u(k)},
 \qquad
 \epsilon_k=(-1)^{|\{s\in u[k-1]:u(k+1)<s<u(k)\}|}.
 \label{term:coordinate}
\end{equation}
This gives the Schubert coordinates.

If $us_k[k]=[k]$, then $A_k(L)=1$. Set
\begin{equation}
\begin{matrix}
D_*(u)=\{k\in D_R(u):us_k[k]\ne[k]\},\qquad
\\
 Z_T=\{L \in N_u^-:A_k(L)=0, k \in T\}, \quad T\subseteq D_*(u). 
\end{matrix}
\label{term:cuts}
\end{equation}
Call $Z_*=Z_{D_*(u)}$ the \emph{terminal core}. Since $D_R(u)$ consists of all possible terminal letters, only the positions $k \in D_*(u)$ give rise to nontrivial equations. The following proposition gives the geometry of every allowed cut.

\begin{proposition}[Geometry of terminal cuts]
\label{term:cut-geometry}
Each $Z_T$ in \eqref{term:cuts} is a nonempty open subset of an affine space of dimension $\ell(u)-|T|$. In particular, it is smooth, irreducible, and rational, with $\codim_{N_u^-}Z_T=|T|$. A cut indexed by a subset of $D_R(u)$ is nonempty exactly when that subset lies in $D_*(u)$.
\end{proposition}

\begin{proof}
By \eqref{term:coordinate}, the equations of $Z_T$ set $|T|$ independent coordinates to zero. It remains to find a point on this coordinate subspace where all Gaussian pivots are nonzero. Up to a nonzero constant, pivot $j$ is $\Delta_{[j],u[j]}(Q)$. Match the common row and column indices on the diagonal. The remaining rows and columns are
\[
 R=[j]\setminus u[j],\qquad C=u[j]\setminus[j].
\]
Every $r\in R,c\in C$ satisfies $r\le j<c$ and $u^{-1}(r)>j\ge u^{-1}(c)$. Thus $Q_{rc}$ is an independent coordinate. A deleted entry has $u^{-1}(r)=u^{-1}(c)+1$. Only the pair of positions $(j+1,j)$ can meet both conditions.

\begin{center}
\small
\begin{tabular}{@{}l >{\raggedright\arraybackslash}p{.70\linewidth}@{}}
\toprule
$|R|=|C|$ & Completion of the diagonal matching\\
\midrule
$0$ & The diagonal already matches every row.\\[3pt]
$1$ & Deleting the only pair would require $j\in T$ and
      $us_j[j]=[j]$, which contradicts $T\subseteq D_*(u)$.\\[3pt]
$\ge2$ & Choose a bijection $R\to C$. If it uses the missing entry,
          exchange its column with the column of any other pair.\\
\bottomrule
\end{tabular}
\end{center}

The off-diagonal edges of a matching determine its remaining diagonal entries. Distinct determinant terms therefore give distinct monomials in the independent coordinates. Each pivot is a nonzero polynomial on the coordinate subspace, hence their product is nonzero there. Its nonvanishing gives the claimed open subset. For $k\in D_R(u)\setminus D_*(u)$ the defining equation becomes $1=0$.
\end{proof}

\noindent\emph{Adjusting one equation.} The preceding proof imposes all equations of a cut simultaneously in Schubert coordinates. The following operation gives a local adjustment directly on $L$: on $C_k\ne0$, it moves $L$ into $A_k=0$ without changing the other terminal minors. It also shows that this operation is defined along the entire hypersurface $A_k=0$.

\begin{lemma}[The terminal determinant identity]
\label{term:determinant}
For $k\in D_R(u)$,
\begin{equation}
 A_kG_k-F_kC_k=F_{k-1}F_{k+1}.
 \label{term:DJ}
\end{equation}
In particular $C_k$ is a unit on $A_k=0$. On $C_k\ne0$, right multiplication by $I-(A_k/C_k)E_{k+1,k}$ sets $A_k$ to zero, preserves all $A_j$ with $j\ne k$, and leaves the matrix in $N_u^-$.
\end{lemma}

\begin{proof}
Apply Desnanot--Jacobi to rows $(u[k-1],u(k+1),u(k))$, with the first block in increasing order, and columns $[k+1]$. Since $u(k+1)<u(k)$, the row-sorting signs cancel, giving \eqref{term:DJ}. Thus on $A_k=0$ we have $C_k=-F_{k-1}F_{k+1}/F_k$, a unit.

Adding $t$ times column $k+1$ to column $k$ fixes every $A_j$ with $j\ne k$ and sends $(A_k,F_k)$ to $(A_k+tC_k,F_k+tG_k)$. For $t=-A_k/C_k$, this is
\[
 (0,-F_{k-1}F_{k+1}/C_k).
\]
The operation preserves lower unitriangularity and lies in the $k$th minimal parabolic, so the only possible Bruhat cells are $u$ and $us_k$. The latter should satisfy the condition $F_k=0$, so the new matrix could only be in $N_u^-$.
\end{proof}

For $k\in D_R(u)$ put $x_{\bar k}(t)=I+tE_{k+1,k}$. In \cite[Theorem~7.2]{Quan}, the union of the factorization charts ending in $\bar k$ has complement $D^0_{\bar k}\cup D^1_{\bar k}$. Here $D^0_{\bar k}$ is the complement of $G^{us_k,e}x_{\bar k}(\C^\times)$ in $G^{u,e}$. To get $D^1_{\bar k}$ we restrict the first factor to its factorization deep locus and take the closure in $G^{u,e}$.

\begin{proposition}[Terminal cuts and the tracking formula]
\label{term:tracking}
Let $\zeta^{u,e}$ be the Fomin--Zelevinsky twist and define $\Phi_u:G^{u,e}\to G^{u,e}$ by $\Phi_u(g)=(\zeta^{u,e}(g))^{-1}$. Then
\[
 \Phi_u(Z_T\times H)=\bigcap_{k\in T}D^0_{\bar k},\qquad T\subseteq D_*(u).
\]
In particular, if $u\ne e$ and $D_*(u)=D_R(u)$, the terminal core corresponds to choosing $D^0_{\bar k}$ for every terminal letter in the tracking formula.
\end{proposition}

\begin{proof}
Take $k\in D_R(u)$ and $y\in G^{u,e}$. As in Lemma~\ref{term:determinant}, $yx_{\bar k}(-t)$ lies in $G^{us_k,e}$ iff $F_k(y)-tG_k(y)=0$. Since $F_k(y)\ne0$, we have $y\in D^0_{\bar k}$ iff $G_k(y)=0$.

The twist reverses the word and inversion reverses it again. Thus $\Phi_u$ takes each word torus to the factorization torus of the same word \cite[Theorems~1.6 and~1.10]{FZ99}. For $g=Lh$, use the signed representative $\dot u$ from the twist formula in \eqref{term:gaussian} and write
\[
 \dot u^{-1}g=KR,\qquad K=\dot u^{-1}Q\dot u,\qquad R=U^{-1}D^{-1}h.
\]
By \eqref{term:schubert-positions} and \eqref{term:coordinate}, $K$ is lower unitriangular and $K_{k+1,k}=\pm A_k(L)/F_k(L)$. By \cite[(1.12)]{FZ99}, $y=\Phi_u(g)=SR^TS$ with $S=\diag(1,-1,\ldots,(-1)^{n-1})$.

Put $J=u[k]$. Since $g$ is lower triangular and $u(k+1)<u(k)$,
\[
 0=\Delta_{[k]',J}(\dot u^{-1}g)
  =K_{k+1,k}\Delta_{[k],J}(R)+\Delta_{[k]',J}(R).
\]
Since $K$ is lower unitriangular, only $[k]$ and $[k]'$ occur in this expansion. The two minors of $R$ are $F_k(y)$ and $G_k(y)$ up to sign. Thus $G_k(y)=0$ iff $A_k(L)=0$. Taking the intersection over $k\in T$ gives the result.
\end{proof}

\subsection{Zeros in reduced-word seeds}

Let $\eta_*$ be the geometric generic point of the terminal core $Z_*$. For a reduced word $\mathbf a=(i_1,\ldots,i_\ell)$ of $u$, put $p_t=s_{i_1}\cdots s_{i_t}$. The minor variable at position $t$, of label $k=i_t$, is $x_t=\Delta_{p_t[k],[k]}(L)$. The position is mutable if another $k$ follows, and the last $k$ carries $F_k$.

Write $u=p_tv$. In the reversed word for $u^{-1}$, the prefix just before the letter at $t$ is $q=v^{-1}=u^{-1}p_t$, so $q\le_R u^{-1}$. With $K=\dot u^{-1}Q\dot u$, equation~\eqref{term:flag-ratio} gives
\begin{equation}
 \frac{x_t}{F_k}
 =\Delta_{p_t[k],u[k]}(Q)
 =c_t\Delta_{q[k],[k]}(K),
 \qquad c_t\in\C^\times.
 \label{term:reverse-minor}
\end{equation}
On the subspace defining $Z_*$, the matrix $K$ is lower unitriangular. Its independent entries, up to fixed nonzero factors, are exactly the entrices $K_{ab}$ with $a>b$ and $u(a)<u(b)$, except for $K_{j+1,j}=0$ when $j\in D_*(u)$.

\begin{lemma}[Triangular matching]
\label{term:matching}
For $q\le_R u^{-1}$, the following test holds on this subspace.
\begin{equation}
 \Delta_{q[k],[k]}(K)\equiv0
 \quad\Longleftrightarrow\quad q[k]=[k]' \text{ and } k\in D_*(u).
 \label{term:matching-test}
\end{equation}
\end{lemma}

\begin{proof}
Match the indices common to $q[k]$ and $[k]$ on the diagonal. The remaining rows are $A=q[k]\setminus[k]$ and the remaining columns are $B=[k]\setminus q[k]$. For $a\in A$, $b\in B$, we have $a>k\ge b$ and $q^{-1}(a)\le k<q^{-1}(b)$. Since $q\le_R u^{-1}$, every inversion of $q^{-1}$ is an inversion of $u$, so $u(a)<u(b)$. Thus every pair in $A\times B$ is available except possibly $(k+1,k)$. If a bijection uses this missing pair and $|A|\ge2$, exchanging its column with that of a second pair completes the matching. The off-diagonal entries in a matching determine all its diagonal entries, so its monomial cannot cancel.

It remains to check $A=\{k+1\}$ and $B=\{k\}$. Here $q[k]=[k]'$, and lower triangularity gives $\Delta_{[k]',[k]}(K)=K_{k+1,k}$. As $u(k+1)<u(k)$, this entry vanishes on the subspace precisely when $k\in D_*(u)$.
\end{proof}

A useful criterion for the vanishing of a mutable variable is below. We will use it to identify the zero mutable variables at the generic point of the terminal core, and to show that they are independent and form a forest in the incidence graph.

\begin{proposition}[Generic word zeros on the terminal core]
\label{term:exact-zeros}
Let $\mathbf a=i_1\ldots i_\ell$ be a reduced word for $u$, and $\eta_*$ be the generic point of the terminal core $Z_*$.

A mutable position $t$ of label $k=i_t$ satisfies $x_t(\eta_*)=0$ if and only if $t$ is the second-to-last(last mutable) occurrence of $k$ in $\mathbf a$ and no adjacent label $k\pm 1$ follows the last occurrence of $k$. At every such position we have $k\in D_*(u)$ and $x_t=A_k$.
\end{proposition}

\begin{proof}
By Proposition~\ref{term:cut-geometry}, $Z_*$ is a nonempty open subset of its coordinate subspace in $\mathcal N(u)$, so $x_t(\eta_*)=0$ holds precisely when $x_t/F_k$ vanishes identically there. By \eqref{term:reverse-minor} and Lemma~\ref{term:matching}, this occurs if and only if $k\in D_*(u)$ and $q[k]=[k]'$, where $q=u^{-1}p_t$. In that case $p_t[k]=uq[k]=us_k[k]$, hence $x_t=A_k$.

Along any reduced word for $w\in S_n$, only occurrences of $j$ change the image of $[j]$ under the prefixes, and each such occurrence strictly increases the sum of its elements. In particular, $w[j]=[j]$ if and only if $j\notin\Supp(w)$.

Apply this to the reduced word $i_\ell \ldots i_{t+1}$ for $q$. Since $\sum[k]'=\sum[k]+1$, we have $q[k]=[k]'$ if and only if $k$ appears exactly once in this word and the prefix $q'$ preceding it satisfies $q's_k[k]=[k]'$. Because $k\notin\Supp(q')$ gives $q'[k]=[k]$, the equality $q's_k[k]=[k]'$ is equivalent to $q'(k)=k$ and $q'(k+1)=k+1$, hence to $q'[j]=[j]$ for all $j\in\{k-1,k+1\}\cap[n-1]$, i.e., $k\pm 1\notin\Supp(q')$. Reading $\mathbf a$ forward, this says precisely that $t$ is the second-to-last(last mutable) occurrence of $k$ and no label $k\pm 1$ follows the last occurrence of $k$.

Finally, this condition automatically implies $k\in D_*(u)$: every letter after the last $k$ commutes with $s_k$, so moving the last $k$ to the end yields a reduced word for $u$ ending in $k$, giving $k\in D_R(u)$. Deleting that terminal $k$ leaves a reduced word for $us_k$ still containing $k$ (at position $t$), so $k\in\Supp(us_k)$ and hence $us_k[k]\ne[k]$.
\end{proof}
\subsection{The forest of incidence}
\label{term:sec-forest}

\begin{lemma}[Terminal incidence forest]
\label{term:forest}
The zero mutable variables at $\eta_*$ are independent in each word seed. Their incidence graph with the other mutable positions, with arrow orientations forgotten, is a simple forest.
\end{lemma}

\begin{proof}
For a label of zero $k$, write $z_k$ for its last mutable variable and $f_k=z_k^+$ for its final position. Adjacent labels cannot both have zero variables, since each zero variable will give its last occur after variables with label next to it (see Lemma \ref{term:exact-zeros}). Then $z_k$ have distinct, pairwise nonadjacent labels, so no BFZ arrow joins them by horizontal rule \eqref{mix:horizontal-rule} or inclined rule \eqref{mix:inclined-rule}.

By the horizontal rule \eqref{mix:horizontal-rule}, the only possible mutable neighbor of $z_k$ with label $k$ is its preceding occurrence, which has no zero neighbor. Also, Lemma \ref{term:exact-zeros} shows that $z_k$ is the only zero of label $k$, and neither adjacent label has a zero.

Now let $v$ be a mutable position of label $j=k\pm1$. Its successor $v^+$ also has label $j$, so $v^+<f_k$ by Proposition~\ref{term:exact-zeros}. All four positions have the same sign, so the inclined rule \eqref{mix:inclined-rule} requires the intervals $(v,v^+)$ and $(z_k,f_k)$ to overlap. Since $v^+<f_k$, there is only one possible order:
\begin{equation}
 v<z_k<v^+<f_k.
 \label{term:interlacing}
\end{equation}
At most one interval between consecutive occurrence of $j$ contains $z_k$, so $z_k$ has at most one mutable neighbor of label $j$. Consequently, a nonzero vertex of label $j$ can meet two zeros only if it joins $z_{j-1}$ to $z_{j+1}$. At most one vertex joins that pair, since $z_{j-1}$ has at most one neighbor of label $j$.

To prove that the incidence graph has no cycle, we delete all isolated nonzero vertices and nonzero leaves (none of which can lie on a cycle) and contract each two-edge path by a degree-$2$ nonzero vertex into a single edge. Every cycle in the original graph persists under this reduction, so it suffices to check that the resulting graph on the vertices $z_k$ is acyclic. Each new edge joins $z_k$ to $z_{k+2}$ for some $k$, with no parallel edges, so the reduced graph is a subgraph of the two paths on the odd and even labels., and it's therefore acyclic.
\end{proof}

\begin{figure}[!htb]
\centering
\begin{tikzpicture}[
  every node/.style={font=\small},
  zero/.style={circle,draw,fill=black!12,minimum size=7mm,inner sep=0pt},
  unit/.style={rectangle,draw,minimum size=5.5mm,inner sep=0pt},
  line width=.6pt,x=1cm,y=1cm]
  \node[zero,label=below:$z_1$] (z1) at (0,0) {$5$};
  \node[zero,label=below:$z_3$] (z3) at (2.5,0) {$7$};
  \node[unit] (v1) at (-.75,1.1) {$1$};
  \node[unit] (v4) at (1.25,1.1) {$4$};
  \node[unit] (v3) at (3.25,1.1) {$3$};
  \node[unit] at (1.25,1.95) {$2$};
  \draw (v1)--(z1)--(v4)--(z3)--(v3);
  \draw[->,>=stealth] (3.8,.55)--node[above] {suppress $4$}(6.1,.55);
  \node[zero] (w1) at (6.9,.55) {$1$};
  \node[zero] (w3) at (8.7,.55) {$3$};
  \draw (w1)--(w3);
\end{tikzpicture}
\caption{Terminal incidence for $1232143213$.}
\label{fig:term-incidence}
\end{figure}
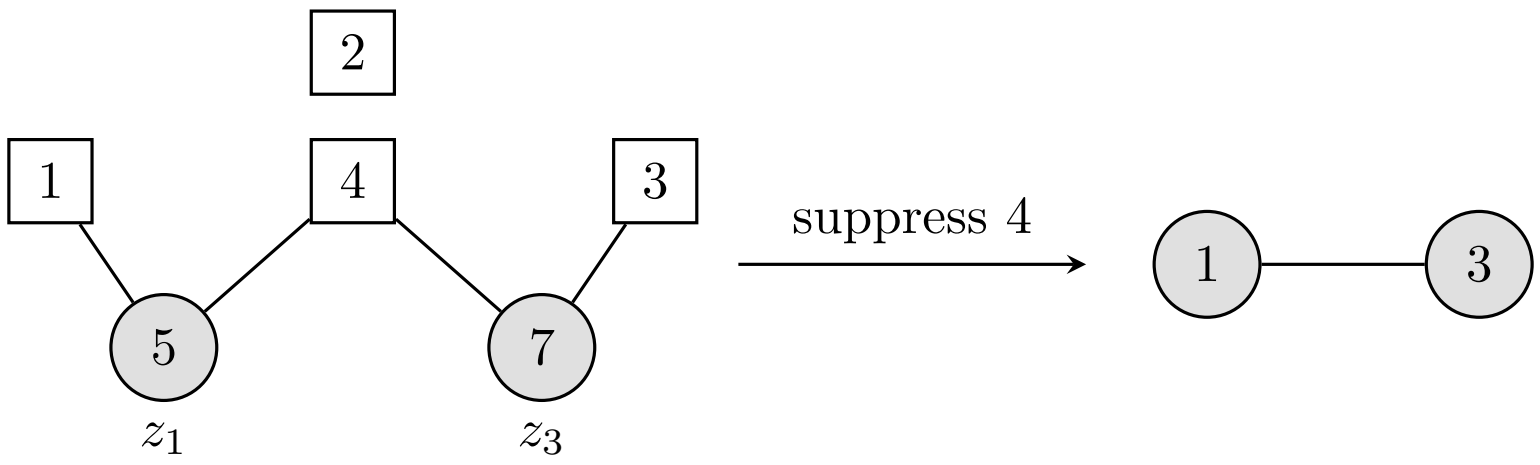

For the reduced word $1232143213$ of $54321$, the labels $1,3$ give the zero positions $5,7$ at $\eta_*$. On the label-$2$ string the interval from $4$ to $8$ contains both zeros, whose final occurrences are $9,10$. Suppressing their shared neighbor gives the edge between the two peak labels in Figure~\ref{fig:term-incidence}.

\subsection{One-sided strictness: coverage of the terminal core}
\label{term:sec-coverage}

We now turn to proving that $\Dfull\subsetneq\Drw$ strictly holds on one-sided double Bruhat cells of ordered indecomposable permutations in rank at least four. 

Recall that a permutation is \emph{ordered indecomposable} if it admits no factorization across an ordered cut; both ordered cuts and the inversion graphs $G(w), H(w)$ used below are developed independently in Sections~\ref{cls:sec-ordered-cuts}--\ref{cls:sec-inversion-graphs}.

\begin{proposition}[One-sided strictness on an indecomposable block]
\label{cls:one-sided-escape}
Suppose $u\in S_n$ is ordered indecomposable and $n\ge 4$. Then
\[
 \Dfull(G^{u,e})\subsetneq\Drw(G^{u,e})
 \qquad\text{and}\qquad
 \Dfull(G^{e,u})\subsetneq\Drw(G^{e,u}).
\]
More precisely, on the lower unipotent slice $N_u^-$, the terminal core $Z_*$ is contained in the word deep locus, while a single reachable seed torus meets $Z_*$ in a nonempty open subset.
\end{proposition}

To prove it on the whole lower cell $G^{u,e}=N_u^-\times H$, we separate the argument by two steps: first, every reduced-word torus misses the terminal core $Z_*$, and then construct a reachable seed torus covering $Z_*$ in a nonempty open subset. Any point in that intersection lies in $\Ufull\setminus\Urw$, implying the strictness on $G^{u,e}$.

The first step is given by that every right descent of $u$ produces a label of zero cluster variable. If we know that $D_*(u)=D_R(u)$, the final letter $k$ of any reduced word cannot appear only once, so its second-to-last occurrence supplies a mutable coordinate that vanishes on all of $Z_*$.

\begin{lemma}[Word-torus exclusion of the terminal core]
\label{term:core-exclusion}
If $u\in S_n$ is ordered indecomposable and $n\ge 4$, then $D_*(u)=D_R(u)$ and $Z_*\times H\subseteq\Drw(G^{u,e})$ inside the reduced-word deep locus.
\end{lemma}

\begin{proof}
Suppose that some $k\in D_R(u)$ satisfies $us_k[k]=[k]$. Then $us_k$ belongs to the parabolic subgroup omitting $s_k$ and therefore factors as $us_k=ab$, where $a$ uses only simple roots $1,...,k$ and $b$ uses only simple roots $k+1,...,n$. If $k\ge 2$, then $u=a(bs_k)$ is an ordered factorization across the cut after root $k-1$; if $k=1$, then $u=bs_1$ gives the opposite ordered factorization across the cut after root $1$. Because $n\ge 4$, both cuts are valid, contradicting the ordered indecomposability of $u$. Thus $D_*(u)=D_R(u)$.

Now let $\mathbf a$ be any reduced word for $u$, and let $k\in D_R(u)$ be its terminal letter. The label $k$ must also occur earlier in $\mathbf a$: otherwise the prefix before the final $k$ would omit $k$, fixing $[k]$ and forcing $us_k[k]=[k]$, contrary to what was just proved. Since $k$ stands at the end of $\mathbf a$, no adjacent label $k\pm 1$ follows it. By Proposition~\ref{term:exact-zeros}, the second-to-last occurrence of $k$ carries a mutable variable $A_k$. Because $k\in D_*(u)$, this variable vanishes identically on $Z_*$, so the word torus of $\mathbf a$ do not cover $Z_*$. As $\mathbf a$ was arbitrary, every word torus on $N_u^-$ misses $Z_*$, this gives the proof.
\end{proof}

Now, we will turn to construct a reachable seed torus to cover $Z_*$. Since Lemma~\ref{term:forest} already tells us that the vanishing mutable coordinates at $\eta_*$ in any reduced-word seed are independent with a simple incidence forest, local forest peeling (Theorem~\ref{thm:local-peeling}) reduces coverage to verifying that $\eta_*$ has trivial dilation stabilizer. 

In the Schubert coordinates, $\eta_*$ is defined by setting $Q_{u(k+1),u(k)}=0$ for $k\in D_*(u)$, so its diagonal stabilizer is governed by the remaining nonzero entries of $Q$. To track these entries, define $H_*$ to be the graph on $\{1,\ldots,n\}$ whose edges are the pairs $\{r,s\}$ corresponding to the Schubert coordinates $Q_{rs}$ in \eqref{term:schubert-positions}, except for the deleted pairs $\{u(k+1),u(k)\}$ for $k\in D_*(u)$. Let $c(H_*)$ be the number of connected components of $H_*$ (including isolated vertices), and recall that $b=n-|\Supp(u)|$ is the number of standard Levi blocks.

\begin{proposition}[Coverage of the terminal core]
\label{thm:terminal-coverage}
If $H_*$ is connected and $u$ has one standard Levi block, then a reachable seed torus contains the geometric generic point $\eta_*$ of $Z_*$, and hence meets $Z_*$ in a nonempty open subset.
\end{proposition}

\begin{proof}
We first compute $\Stab_{\Dil}(\eta_*)$ from $H_*$. By Proposition~\ref{term:cut-geometry}, every undeleted Schubert coordinate is nonzero at $\eta_*$. A diagonal $h\in H$ therefore fixes $Q$ by conjugation if and only if its entries are constant on each connected component of $H_*$. Since $\dot u^{-1}h^{-1}\dot u\in H$, the matrices $hQh^{-1}\dot u=hQ\dot u(\dot u^{-1}h^{-1}\dot u)$ and $hQ\dot u$ represent the same flag, whose lower unitriangular representative in \eqref{term:gaussian} is $hLh^{-1}$. Thus $Q$ and $L$ have the same conjugation stabilizer in $H$.

Since $L$ is lower unitriangular, any diagonal pair $(h_1,h_2)$ fixing $L$ should satisfy $h_1=h_2$. Every edge of $H_*$ joins two values inverted by $u$ and hence lies in one standard Levi block. Quotienting by the diagonals constant on each standard Levi block, as in Proposition~\ref{prop:support-stabilizer}, gives
\begin{equation}
 \Stab_{\Dil}(\eta_*)\simeq (\GG)^{c(H_*)-b}.
 \label{term:stabilizer}
\end{equation}

When $c(H_*)=1$ and $b=1$, this stabilizer is trivial. Fix any reduced-word seed, by Lemma~\ref{term:forest}, the zero mutable coordinates at $\eta_*$ are independent and their incidence graph with the nonzero mutable coordinates is a simple forest with edge weights $1$. Restricting to the double zeros preserves this forest structure. Theorem~\ref{thm:local-peeling} therefore yields a mutation sequence to a seed torus containing $\eta_*$. Since $\eta_*$ is generic in $Z_*$, this torus meets $Z_*$ in a nonempty open subset.
\end{proof}

Lemma~\ref{term:core-exclusion} shows that every word torus misses the terminal core. To finish the proof of Proposition~\ref{cls:one-sided-escape}, we still need to check the two conditions of Proposition~\ref{thm:terminal-coverage}: $H_*$ is connected and $u$ has one standard Levi block. In the next chapter we use inversion graphs to study ordered cuts. We show that for an ordered indecomposable permutation, the inversion graph stays connected after deleting any one vertex. For $n\ge4$, we then show that deleting the edges between consecutive values from such a graph also leaves it connected. We use these facts in Section~\ref{cls:sec-one-sided-strictness} to check both conditions and complete the proof.

\section{The pattern avoidance criterion}
\label{sec:classification}

For which $w$ can we find a point as in Section~\ref{term:sec-coverage}, missed by every word torus but contained in some reachable seed torus? Recall that $\mathcal B=\{3412,3421,4231,4312,4321\}$.

\begin{theorem}\label{thm:classification}
Let $w\in S_n$. With the BFZ frozen minors inverted, the following conditions are equivalent.
\begin{enumerate}
\item $\Dfull(G^{w,w})=\Drw(G^{w,w})$.
\item $\Dfull(G^{w,e})=\Drw(G^{w,e})$.
\item $\Dfull(G^{e,w})=\Drw(G^{e,w})$.
\item $w$ avoids every pattern in $\mathcal B$.
\end{enumerate}
\end{theorem}

We will see that if $w$ avoids $\mathcal B$, we only need to check the equality for $21$ and $321$. Otherwise we get a factor on at least four coordinates which admits no further cut. For this factor we prove Proposition~\ref{cls:one-sided-escape} here and treat the diagonal cell in Section~\ref{sec:diagonal}.

\subsection{Inversion graphs and the five patterns}
\label{cls:sec-patterns}
\label{cls:sec-ordered-cuts}

We first introduce the inversion graph and see why these five patterns appear together. The \emph{inversion graph} $G(w)$ has vertices the values $1,\ldots,n$. Join $a<b$ if $b$ appears before $a$ in $w$. Sending each value to its position gives $G(w)\simeq G(w^{-1})$.

A graph on at least three vertices is \emph{two-vertex-connected} if it is connected and stays connected after deleting any one vertex. We call a maximal two-vertex-connected subgraph, or a bridge together with its ends, a \emph{block}. We omit isolated vertices. A block is \emph{large} if it has at least four vertices.

\begin{lemma}[The five patterns]\label{cls:pattern-blocks}
The permutation $w$ avoids $\mathcal B$ if and only if every block of $G(w)$ is an edge or a triangle.
\end{lemma}

\begin{proof}
By two-connectivity, every large block contains a cycle of length at least four. Take a shortest such cycle. If its length exceeds four, it is chordless. Let $a,d,b,c$ be consecutive vertices with $d$ largest and $a$ preceding $b$ in $w$. Then $c,d,a,b$ occur in this order with $a<b<c$, giving the chord $\{a,c\}$, a contradiction. For the same bound on the length of an induced cycle in an inversion graph, see also Tenner and Vatter~\cite[Proposition~2.3]{TV26}.

Thus a large block exists iff $G(w)$ contains a four-cycle. The corresponding patterns are given below, with chords dashed.
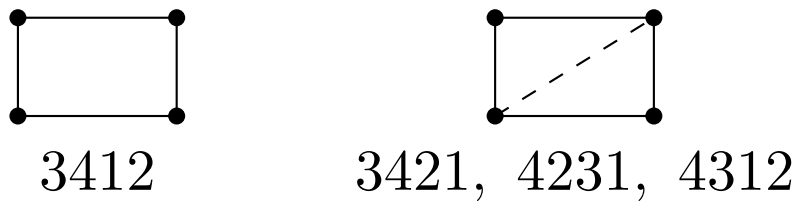
\[
\begin{array}{ccc}
\tikz[baseline=-.4ex]{
  \draw (0,0) rectangle (1.05,.65);
  \foreach \x in {0,1.05} \foreach \y in {0,.65}
    \fill (\x,\y) circle (1.6pt);}
&
\tikz[baseline=-.4ex]{
  \draw (0,0) rectangle (1.05,.65);
  \draw[dashed] (0,0)--(1.05,.65);
  \foreach \x in {0,1.05} \foreach \y in {0,.65}
    \fill (\x,\y) circle (1.6pt);}
&
\tikz[baseline=-.4ex]{
  \draw (0,0) rectangle (1.05,.65);
  \draw[dashed] (0,0)--(1.05,.65) (0,.65)--(1.05,0);
  \foreach \x in {0,1.05} \foreach \y in {0,.65}
    \fill (\x,\y) circle (1.6pt);}
\\[-1pt]
3412 & \qquad 3421,\ 4231,\ 4312\qquad & 4321
\end{array}
\]
\end{proof}

To separate the blocks in a reduced word, take $1\le j\le n-2$ and put $J=\{1,\ldots,j\}$, $K=\{j+1,\ldots,n-1\}$. The subgroups $W_J,W_K$ generated by the respective simple reflections act on $I_{j+1}$ and $\{j+1,\ldots,n\}$. These intervals share one position. We say that $w$ has an \emph{ordered cut} after $j$ if
\[
 w=w_Jw_K\quad\text{or}\quad w=w_Kw_J,\qquad
 w_J\in W_J,\quad w_K\in W_K.
\]
We allow either factor to be the identity. In both cases the left factor is increasing on the interval of the right factor, so the lengths add. We call $w$ \emph{ordered indecomposable} if it has no ordered cut. 

Ordered cut admits us to decompose the two atlases into products of smaller cells. The next section gives a criterion for ordered cuts in terms of the inversion graph.

\subsection{Block decomposition of the two atlases}
\label{cls:sec-products}

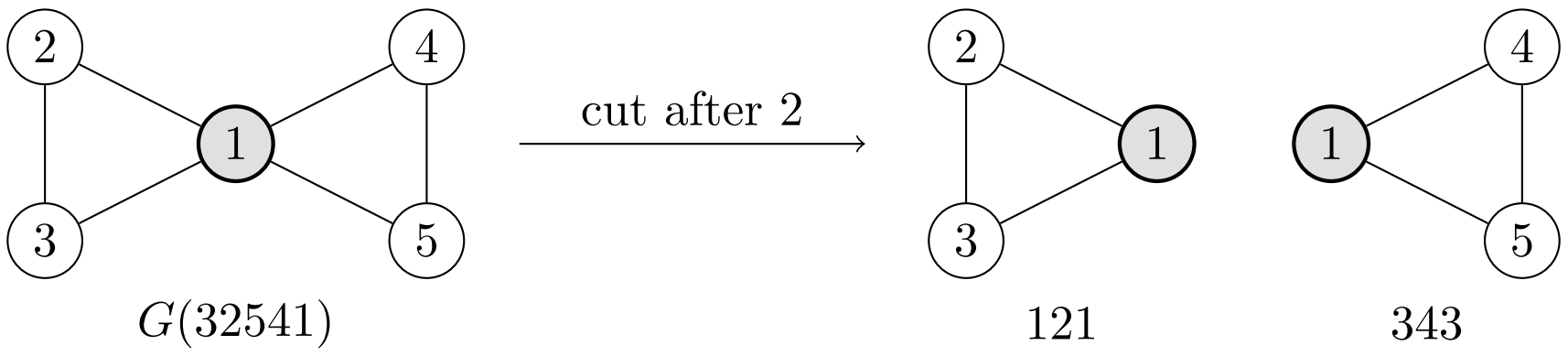
\begin{figure}[!htb]
\centering
\begin{tikzpicture}[x=1cm,y=1cm,font=\small,
 v/.style={circle,draw,fill=white,minimum size=5.4mm,inner sep=0pt},
 shared/.style={v,thick,fill=black!12}]
 \node[v] (a) at (-1.38,.70) {$2$};
 \node[v] (b) at (-1.38,-.70) {$3$};
 \node[shared] (c) at (0,0) {$1$};
 \node[v] (d) at (1.38,.70) {$4$};
 \node[v] (e) at (1.38,-.70) {$5$};
 \draw (a)--(b)--(c)--(a) (d)--(e)--(c)--(d);
 \node at (0,-1.3) {$G(32541)$};
 \draw[->] (2.05,0)--node[above]{cut after $2$}(4.55,0);
 \node[v] (f) at (5.28,.70) {$2$};
 \node[v] (g) at (5.28,-.70) {$3$};
 \node[shared] (h) at (6.66,0) {$1$};
 \node[shared] (i) at (7.92,0) {$1$};
 \node[v] (j) at (9.3,.70) {$4$};
 \node[v] (k) at (9.3,-.70) {$5$};
 \draw (f)--(g)--(h)--(f) (i)--(j)--(k)--(i);
 \node at (5.97,-1.3) {$121$};
 \node at (8.61,-1.3) {$343$};
\end{tikzpicture}
\caption{Cutting $32541$ after $2$. The vertices are values of $w$ and the words give simple labels. The second triangle uses $w_J(3)=1$ in place of $3$.}
\label{fig:cls32541}
\end{figure}

Take $w=32541$ as a example. All four simple labels appear in all reduced words, so we have just one standard Levi block. In Figure~\ref{fig:cls32541} we have two triangles meeting at $1$. To get the first triangle take the first two entries $3,2$ of $w$ and put back the missing value $1$ of $I_3$. This gives $w_J=32145$. Now $w_K=w_J^{-1}w$ reverses the last three positions. We have
\[
  32541=\underbrace{(s_1s_2s_1)}_{32145}\,
         \underbrace{(s_3s_4s_3)}_{12543},
  \qquad \mathbf a=121\mid343.
\]

\begin{lemma}[Test of ordered cut]\label{cls:cut-graph}
For $n\ge3$, $w$ is ordered indecomposable if and only if $G(w)$ is two-vertex-connected. The two orders at a cut after $j$ are given by
\begin{equation}\label{cls:cut-tests}
 \begin{aligned}
 w\in W_JW_K &\quad\Longleftrightarrow\quad \max w(I_j)\le j+1,\\
 w\in W_KW_J &\quad\Longleftrightarrow\quad \max w^{-1}(I_j)\le j+1.
 \end{aligned}
\end{equation}
\end{lemma}

\begin{proof}
If $w=w_Jw_K$, then $w(I_j)=w_J(I_j)\subseteq I_{j+1}$. Conversely, if $w(I_j)\subseteq I_{j+1}$, let $a$ be the missing value as in the example and put
\[
 w_J=(w(1),\ldots,w(j),a,j+2,\ldots,n),\qquad w_K=w_J^{-1}w.
\]
Then $w_K$ fixes $I_j$ pointwise, so $w_K\in W_K$. Applying this to $w^{-1}$ gives the other order.

\emph{Cut to graph.} Take order $J,K$. In $w$ the values of $I_{j+1}$ appear in the order $w(1),\ldots,w(j),a$. The last $n-j$ entries come from $w_K$ by replacing $j+1$ by $a$. Thus we have
\[
\begin{array}{c|c|c}
 \text{Factor}&\text{Values in the factor}&\text{Corresponding values in }w\\ \hline
 w_J & 1,\ldots,j+1 & 1,\ldots,j+1\\
 w_K & j+1,j+2,\ldots,n & a,j+2,\ldots,n
\end{array}
\]
Both rows preserve the value order, hence the inversions. Every value in $I_{j+1}\setminus\{a\}$ precedes all values bigger than $j+1$. So the two graphs give all edges and meet only at $a$. Deleting $a$ disconnects $G(w)$. For the order $K,J$ use $G(w^{-1})\simeq G(w)$.

\emph{Graph to cut.} Choose $a$ such that $G(w)-a$ is disconnected. In the remaining word, each component occupies consecutive positions, since any entry between the ends of an inversion forms an inversion with at least one end. Thus the first component consists of the $k$ smallest remaining values, where $k$ is its size.

Putting $a$ back gives
\[
 a\le k+1 \implies w(I_k)\subseteq I_{k+1},
 \qquad
 a>k+1 \implies w^{-1}(I_k)\subseteq I_{k+1}.
\]
In either case \eqref{cls:cut-tests} gives an ordered cut after $k$.

\[
\begin{array}{c|l|c}
 &\text{In the original permutation}&\text{Cut after }k\\ \hline
 a\le k+1 &\text{The first }k\text{ entries belong to }I_{k+1}. & J,K\\
 a>k+1 &\text{The values of }I_k\text{ occur in the first }k+1\text{ positions}. & K,J
\end{array}
\]
\end{proof}

By Lemma~\ref{cls:pattern-blocks}, we can check pattern avoidance on each block of $G(w)$. We now want to check the equality $\Dfull=\Drw$ in the same way. First, we show that the blocks correspond to the factors of $w$ obtained by ordered cuts.

\begin{lemma}[Factors of $w$]\label{cls:old-permutation-class}
Cut $w$ and then its factors until no ordered cut is possible. After relabeling each acting interval in increasing order, the nonidentity factors correspond to the blocks of $G(w)$. An edge gives $21$ and a triangle gives $321$. A pattern in $\mathcal B$ occurs exactly when some other non-identity final factor comes out.
\end{lemma}

\begin{proof}
At each cut the two graphs meet only at one vertex. A two-vertex-connected subgraph stays, and so does every cycle, hence an edge is a bridge on its side exactly when it is a bridge in the whole graph. Thus the cut separates the blocks. By Lemma~\ref{cls:cut-graph}, a final factor on at least three coordinates has a two-vertex-connected graph. On two coordinates the only nonidentity factor is $21$. A triangle gives all three inversions, hence $321$. Now apply Lemma~\ref{cls:pattern-blocks}. For the reduced words see also \cite[proof of Theorem~3.2]{GL04}.
\end{proof}

We now check that a cut also separates the two atlases. Call a cut \emph{common} to $(u,v)$ if we can take the same order of $J,K$ for both permutations. Every cut of $w$ is common to $(w,w),(w,e),(e,w)$ since $e$ allows either order.

\begin{samepage}
\begin{proposition}[A common ordered cut]\label{cls:ordered-product}
Suppose $(u,v)$ has a common ordered cut after $j$. Let $X_J,X_K$ be the double Bruhat cells for $(u_J,v_J)$ and $(u_K,v_K)$ of $\SL_{j+1}$ and $\SL_{n-j}$ respectively. There is an identification of $G^{u,v}$ with $X_J\times X_K$ such that
\[
 \begin{aligned}
 \Urw(X)&=\Urw(X_J)\times\Urw(X_K),\\
 \Ufull(X)&=\Ufull(X_J)\times\Ufull(X_K).
 \end{aligned}
\]
In particular, $\Dfull=\Drw$ on $X$ if and only if it holds on both factors.
\end{proposition}
\end{samepage}

To prove Proposition~\ref{cls:ordered-product}, take a double word for each factor and put them in the order $J,K$. Write $\binom{B_J}{C_J}$ and $\binom{B_K}{C_K}$ for their extended matrices. Each label occurs in only one part, so the interval $[p,p^+]$ of a mutable position stays in that part. By \eqref{mix:horizontal-rule} and \eqref{mix:inclined-rule} no arrow joins mutable positions across the cut. Within either part the same tests give the original entries.

Group the frozen rows by the labels in $J$ and $K$. The extended matrices of the concatenated word and the product seed then have the forms
\[
 \widetilde B_{\rm word}=
 \left(\begin{array}{cc}
 B_J&0\\0&B_K\\ \hline
 C_J&R\\ S&C_K
 \end{array}\right),
 \qquad
 \widetilde B_{\rm prod}=
 \left(\begin{array}{cc}
 B_J&0\\0&B_K\\ \hline
 C_J&0\\ 0&C_K
 \end{array}\right).
\]
The blocks $R,S$ record frozen variables entering exchanges on the other side. For example, in $(-1,+1\mid-2,+2)$ the frozen row $-2$ has entries $(1,-1)$ in the mutable columns $1,3$, whereas in the product it has entries $(0,-1)$.

We compare mutable variables up to frozen Laurent monomials as in \cite{Fraser}. Write $T_{\mathcal A}=U\times F$ for the seed torus with mutable part $U=(\GG)^m$ and frozen part $F$. Projecting the Fock--Goncharov ensemble map \cite[(11)]{FG} to the unfrozen $\mathcal X$-coordinates gives the map defining $\Dil$ in Section~\ref{sec:local}. For mutable $j$ put $\varepsilon_{jr}=b_{rj}$ and let $M_j^+,M_j^-$ be the two terms in \eqref{eq:exchange}, in order. Then
\[
 p:T_{\mathcal A}\longrightarrow T_{\mathcal X}^{\mathrm{uf}}=(\GG)^m,\qquad
 p^*X_j=\prod_r x_r^{b_{rj}}=M_j^+/M_j^-.
\]

\begin{lemma}[An isomorphism of $\mathcal A$-tori]\label{cls:coefficient-normalization}
Let two seeds of geometric type have tori $T_{\mathcal A,i}=U\times F_i$, maps $p_i$ and common principal matrix $B$. Suppose $\dim F_1=\dim F_2$, both extended matrices have really full rank and the row lattice of $B$ is saturated. Then there is an isomorphism of algebraic tori $\Phi$ fixing $U$ pointwise and making the diagram commute.
\[
\begin{tikzpicture}[baseline=(X.base)]
 \node (A) at (-1.75,0) {$T_{\mathcal A,2}$};
 \node (B) at (1.75,0) {$T_{\mathcal A,1}$};
 \node (X) at (0,-.85) {$T_{\mathcal X}^{\mathrm{uf}}$};
 \draw[->] (A)--node[above] {$\Phi$} (B);
 \draw[->] (A)--node[below left,inner sep=1pt] {$p_2$} (X);
 \draw[->] (B)--node[below right,inner sep=1pt] {$p_1$} (X);
\end{tikzpicture}
\]
After any common mutation sequence, corresponding mutable variables differ under $\Phi$ by frozen Laurent monomials.
\end{lemma}

\begin{proof}
\emph{Mutable coordinates.} By saturation of the common principal matrix $B$, the Smith normal form gives common coordinates on $U$ and $T_{\mathcal X}^{\mathrm{uf}}$ such that
\[
 p_i(u,v,g)=(u\,a_i(g),b_i(g)),\qquad g\in F_i,
\]
where $a_i,b_i$ are monomial maps.

\emph{Frozen coordinates.} Since $p_i$ is surjective with connected kernel by Section~\ref{sec:local} and $\ker b_i=\operatorname{pr}_{F_i}(\ker p_i)$, we can choose frozen coordinates $g=(q,z)$ with $b_i(q,z)=q$ and obtain the required isomorphism
\[
 \Phi(u,v,q,z)=
 \left(u\frac{a_2(q,z)}{a_1(q,z)},v,q,z\right).
\]

\emph{Mutation.} Since the unfrozen $\mathcal X$-coordinates mutate according to the common principal matrix \cite[Proposition~2.2 and (13)]{FG}, the factor $1+p^*X_k$ agrees on both sides, so the assertion follows by induction from
\[
 x_k'=\frac{M_k^-}{x_k}(1+p^*X_k).
\]
\end{proof}

\begin{proof}[Proof of Proposition~\ref{cls:ordered-product}]
Take the order $J,K$. The other order is similar.

\emph{The full atlas.} The two matrices above satisfy the assumptions of Lemma~\ref{cls:coefficient-normalization} by Section~\ref{sec:local} and Corollary~\ref{cor:principal-saturated}. Since the two factors mutate independently and frozen Laurent monomials are units, the isomorphism $\Phi$ identifies the corresponding seed tori and their Laurent rings.

\emph{The cells.} Let $R_s,S_t$ be the seed Laurent rings of the two factors. By \cite[Theorem~2.10]{BFZ},
\[
\begin{aligned}
 \mathcal O(X)
 &\simeq\bigcap_{s,t}(R_s\otimes_{\C}S_t)
 &=\Bigl(\bigcap_sR_s\Bigr)
   \otimes_{\C}\Bigl(\bigcap_tS_t\Bigr)
 &=\mathcal O(X_J)\otimes_{\C}\mathcal O(X_K).
\end{aligned}
\]
For the second equality, take the intersections one factor at a time using a $\C$-basis of the other. Thus $\Phi$ extends to an isomorphism $X\simeq X_J\times X_K$, giving the equality for $\Ufull$.

\emph{The word atlas.} For a reduced double word $\mathbf i$, write $\mathbf i_J,\mathbf i_K$ for its restrictions to the two sets of labels. We claim that
\[
 \Phi(T_{\mathbf i})
 =T_{\mathbf i_J}\times T_{\mathbf i_K}.
\]

Start with the concatenated word. For each sign, all $j$'s precede all $(j+1)$'s. A first braid move across the cut is therefore impossible, since all other moves preserve this order.

Thus every move across the cut leaves the word torus and both restrictions unchanged. A move within one part gives the same mutation or relabeling in that factor \cite[Remark~2.14]{BFZ}. The claim follows by induction on the word moves.

Conversely, any two reduced double words of the factors can be concatenated. This gives the equality for $\Urw$.

The last assertion follows by taking products with a point on any word torus of the other factor.
\end{proof}

For $121\mid343$ in Figure~\ref{fig:cls32541}, the mutable intervals of the lower word are $[1,3]$ and $[4,6]$. The two mutations commute. Proposition~\ref{cls:ordered-product} reduces the comparison for $32541$ to the comparison for $321$ on each of the two triangles. We can now check both pattern avoidance and the equality $\Dfull=\Drw$ on each block of $G(w)$ for $w$ avoiding $\mathcal B$.

\begin{proof}[Proof of sufficiency in Theorem~\ref{thm:classification}]
If $w$ avoids $\mathcal B$, Lemma~\ref{cls:old-permutation-class} and Proposition~\ref{cls:ordered-product} reduce all three equalities to $21$ and $321$. Identity factors are tori. Except for $G^{321,321}$ there is at most one mutable variable. The only possible mutation exchanges $(1,-1)$ and $(-1,1)$ for $21$, or $121$ and $212$ with a common sign for $321$ \cite[Remark~2.14]{BFZ}.

For $G^{321,321}$, the three families outside all factorization tori in \cite[\S8.2, p.~37]{Quan} have isolated support edges $r_1c_3$, $r_3c_1$ and $r_2c_2$, respectively. The Fomin--Zelevinsky twist takes each factorization torus to the word torus for the reversed word and preserves $H\times H$-orbit dimensions \cite[(1.12) and Theorem~1.10]{FZ99}. Since there is one standard Levi block, Proposition~\ref{prop:support-stabilizer} provides a nontrivial effective stabilizer for every point of $\Drw$. Thus $\Drw\subseteq\Dfull$, which proves $(4)\Rightarrow(1),(2),(3)$.
\end{proof}

For necessity, it suffices to prove strict inclusion on each ordered indecomposable factor with at least four coordinates. We first do this for the two one-sided cells, completing the proof of Proposition~\ref{cls:one-sided-escape}, then deal with the diagonal cell in Section~\ref{sec:diagonal}.

\subsection{One-sided strictness}
\label{cls:sec-one-sided-strictness}
\label{cls:sec-inversion-graphs}

Let $u\in S_n$ be ordered indecomposable and $n\ge4$. To apply Proposition~\ref{thm:terminal-coverage}, it suffices to show that $H_*$ is connected, since each edge lies within a standard Levi block.

Recall that $H_*$ omits the edges $\{u(k),u(k+1)\}$ of $G(u)$ for $k\in D_*(u)=D_R(u)$ (Lemma~\ref{term:core-exclusion}). To get $H(w)$, delete the edges between consecutive \emph{values} from $G(w)$. Under $u(i)\mapsto i$, consecutive \emph{positions} in $u$ become consecutive \emph{values} in $u^{-1}$, so $H_*\simeq H(u^{-1})$.

\begin{samepage}
For $u=3421$ the descents are $2$ and $3$. Compare $H_*$ with $H(u)$. The graph $H_*$ will occur again in Section~\ref{sec:diagonal}.
\begin{center}
\small
\begin{tabular}{@{}ccl@{}}
\toprule
Graph & Edges deleted from $G(3421)$ & Remaining path\\
\midrule
$H_*$ & $\{2,4\},\{1,2\}$ &
\tikz[baseline=-.55ex,x=.72cm]{\draw (0,0)--(3,0);
  \foreach \x/\v in {0/2,1/3,2/1,3/4}
  \node[circle,draw,fill=white,inner sep=1.5pt] at (\x,0) {$\v$};}\\[5pt]
$H(u)$ & $\{1,2\},\{2,3\}$ &
\tikz[baseline=-.55ex,x=.72cm]{\draw (0,0)--(3,0);
  \foreach \x/\v in {0/3,1/1,2/4,3/2}
  \node[circle,draw,fill=white,inner sep=1.5pt] at (\x,0) {$\v$};}\\
\bottomrule
\end{tabular}
\end{center}
Reading the first path by positions gives $3$--$1$--$4$--$2$ in $H(u^{-1})$.
\end{samepage}

\begin{lemma}[Deleting edges between consecutive values]\label{cls:deleted-connectivity}
If $n\ge4$ and $G(w)$ is two-vertex-connected, then $H(w)$ is connected.
\end{lemma}

\begin{proof}
In all five forbidden patterns, every pair of nonconsecutive values is an inversion. Deleting the edges between consecutive values gives the same path
\[
 H(3412)=H(3421)=H(4231)=H(4312)=H(4321)=
 \tikz[baseline=-.55ex,x=.72cm]{\draw (0,0)--(3,0);
   \foreach \x/\v in {0/3,1/1,2/4,3/2}
   \node[circle,draw,fill=white,inner sep=1.5pt] at (\x,0) {$\v$};}\,.
\]
If $a<b<c<d$ form one of these patterns in $w$, the path $c$--$a$--$d$--$b$ remains in $H(w)$ since each step changes the value by at least two.

We need to find a path between the ends of each deleted edge. By two-connectivity, the edge should lie on a cycle. A shortest such cycle has no chord, so by the proof of Lemma~\ref{cls:pattern-blocks} it is a triangle or a four-cycle. The path above connects the vertices of any four-cycle, since they form one of the five patterns.

For a triangle, it loses at most one edge unless its values are $a,a+1,a+2$. In this case $a+1$ must have a neighbor $x$ outside the triangle. Otherwise all values below $a$ followed by $a+1$ and all above $a+2$ follow it. The former can meet the rest of the graph only through $a+2$, the latter only through $a$, contradicting two-connectivity when $n \ge 4$.

If $x<a$, then $a+2,a+1,x$ occur in this order, so $x$ is also joined to $a+2$. Similarly, if $x>a+2$, it is joined to $a$. Replacing the side between these two neighbors by the path through $x$ gives a four-cycle, so all three vertices remain connected in $H(w)$.
\end{proof}

\begin{proof}[Proof of Proposition~\ref{cls:one-sided-escape}]
By Lemma~\ref{cls:cut-graph}, $G(u^{-1})\simeq G(u)$ is two-vertex-connected. Thus $H_*\simeq H(u^{-1})$ is connected by Lemma~\ref{cls:deleted-connectivity}. Proposition~\ref{thm:terminal-coverage} now gives a reachable seed torus $T$ meeting $Z_*$ in a nonempty open subset. By Lemma~\ref{term:core-exclusion},
\[
 \varnothing\ne (T\cap Z_*)\times H
 \subseteq \Drw(G^{u,e})\setminus\Dfull(G^{u,e}).
\]
Since $u^{-1}$ is also ordered indecomposable by Lemma~\ref{cls:cut-graph}, apply the lower case to $u^{-1}$ and transpose by Lemma~\ref{lem:transpose-atlases}.
\end{proof}

If $w$ contains a pattern in $\mathcal B$, Lemma~\ref{cls:old-permutation-class} gives an ordered indecomposable factor on at least four coordinates. Proposition~\ref{cls:one-sided-escape} gives strict inclusion on both one-sided cells of this factor, hence on those of $w$ by Proposition~\ref{cls:ordered-product}. This proves $(2)\Rightarrow(4)$ and $(3)\Rightarrow(4)$ in Theorem~\ref{thm:classification}.

\newpage
\section{Necessity for the diagonal cell}
\label{sec:diagonal}

If $w$ contains a pattern in $\mathcal B$, Lemma~\ref{cls:old-permutation-class} gives an ordered indecomposable factor on at least four coordinates. With Proposition~\ref{cls:ordered-product}, the following result for this factor will prove $(1)\Rightarrow(4)$ in Theorem~\ref{thm:classification}. 

\begin{proposition}\label{cls:diagonal-escape}
If $w\in S_n$ is ordered indecomposable and $n\ge4$, then $\Dfull(G^{w,w})\subsetneq\Drw(G^{w,w})$.
\end{proposition}

We will prove Proposition~\ref{cls:diagonal-escape} by finding some $\eta\in\Drw(G^{w,w})\setminus\Dfull(G^{w,w})$ that is not in any word torus, but covered after mutation. This story is similar to what we did in Section~\ref{sec:terminal}.
\subsection{Terminal minors and the diagonal cell}
\label{cls:sec-diagonal-family}

We use the terminal letters as in Lemma~\ref{term:core-exclusion}. For a double word its sign can be plus or minus. Put $I'_k=s_kI_k$ and define
\begin{equation}\label{mix:terminal-equations}
\begin{array}{c|c|l}
 \text{the last letter}&\text{state before it}&\text{terminal minor}\\ \hline
 -i,\ i\in D_R(u)&(us_i,e)& A_i^-(x)=\Delta_{us_iI_i,I_i}(x)\\[2pt]
 +j,\ j\in D_R(v)&(u,s_j)& A_j^+(x)=\Delta_{uI_j,I'_j}(x).
\end{array}
\end{equation}

Take $w$ as in Proposition~\ref{cls:diagonal-escape}. We will use the terminal core $Z_*$ of the one-sided cell to make both kinds of terminal minors in \eqref{mix:terminal-equations} vanish on $G^{w,w}$.

Let $Q$ represent a point of $Z_*$ as in \eqref{term:gaussian} and put $K=\dot w^{-1}Q\dot w$ as in \eqref{term:reverse-minor}. In $Q\dot w=\dot wK$, $Q$ is upper unitriangular and $K$ is lower unitriangular. For $G^{w,w}$ we want a lower triangular factor on the left of $\dot w$ and an upper triangular one on the right. So we take $g=Q^T\dot w$. Since $\dot w^{-1}=\dot w^T$, we have $\dot w^{-1}Q^T\dot w=K^T$. Thus
\[
 g=Q^T\dot w\in B^-\dot wB^-,\qquad g=\dot wK^T\in B\dot wB.
\]
Using $g=\dot wK^T$, for $k\in D_R(w)$ we get
\[
 A_k^-(g)=\pm\Delta_{I'_k,I_k}(K^T)=0,\qquad
 A_k^+(g)=\pm\Delta_{I_k,I'_k}(K^T)=\pm K_{k+1,k}.
\]
In the first minor the last row is zero. In the second one, expanding along the last row leaves an upper unitriangular block. By Lemma~\ref{term:core-exclusion}, $D_*(w)=D_R(w)$, so \eqref{term:coordinate} gives $K_{k+1,k}=\pm Q_{w(k+1),w(k)}=0$ on $Z_*$. For $k\notin D_R(w)$ this entry is already zero since $Q$ is upper triangular. Hence the whole family lies in $\Drw(G^{w,w})$ for otherwise there will be a chart generated by a word covering this point, which gives its last mutable variable as a non-zero determinant.

Let $\eta$ be the geometric generic point of this family. To compute $\Stab_{\Dil}(\eta)$ by Proposition~\ref{prop:support-stabilizer}, we need to count the connected components of $\Gamma(\eta)$. We can use $H_*$ of Section~\ref{term:sec-coverage} for this count, since contracting edges does not change the number of connected components.

In $g=Q^T\dot w$ the diagonal entries of $Q$ give a perfect matching $r_a c_{w^{-1}(a)}$, $1\le a\le n$. Contract each such edge to $a$. At $\eta$ every free $Q_{rs}$ is nonzero by Proposition~\ref{term:cut-geometry}. It gives the edge $r_s c_{w^{-1}(r)}$, now joining $s$ to $r$. These are exactly the edges of $H_*$.

For $w=3421$ take$Q_{12}=Q_{24}=0$, $(Q_{13},Q_{14},Q_{23})=(2,3,5)$ with the minus sign in the last column of $\dot w$ to make its leading principal minors non-zero. Contracting the dashed edges gives the path $2,3,1,4$.
\begin{center}
\begin{tikzpicture}[x=1.24cm,y=1cm,font=\small,
 rowv/.style={circle,draw,minimum size=6.2mm,inner sep=1pt},
 colv/.style={rectangle,draw,minimum size=5.7mm,inner sep=1pt},
 edgevar/.style={font=\footnotesize,inner sep=1.3pt,fill=white}]
 \node[anchor=east] at (-.39,-.08)
 {$g=\begin{pmatrix}0&0&0&-1\\0&0&1&0\\1&0&5&-2\\0&1&0&-3\end{pmatrix}$};
 \foreach \i/\a/\b in {0/2/3,1/3/1,2/1/4,3/4/2}{
   \node[rowv] (r\a) at (\i,.70) {$r_{\a}$};
   \node[colv] (c\b) at (\i,-.70) {$c_{\b}$};
   \draw[dashed] (r\a)--(c\b);
   \node[rowv] (v\a) at ({\i+5},0) {$\a$};
 }
 \foreach \a/\b/\j in {3/2/3,3/1/4,4/1/4}{
   \draw (r\a)--node[edgevar] {$Q_{\b\a}$} (c\j);
   \draw (v\a)--node[above,font=\footnotesize] {$Q_{\b\a}$} (v\b);
 }
 \draw[->,semithick] (3.34,0)--node[above,font=\footnotesize] {contract} (4.62,0);
 \node at (1.5,-1.30) {$\Gamma(g)$};
 \node at (6.5,-.66) {$H_*(3421)$};
\end{tikzpicture}
\end{center}
By Section~\ref{cls:sec-one-sided-strictness}, $q(\eta)=c(H_*)=1$. Since every edge of $H_*$ lies in one standard Levi block, $b=1$. Thus $\Stab_{\Dil}(\eta)=1$ by Proposition~\ref{prop:support-stabilizer}.

\subsection{Zeros in a separated word}
\label{cls:sec-diagonal-zeros}

By Lemma~\ref{lem:transpose-atlases} we can also deal with $\eta^T$. Put $v=w^{-1}$ then $\dot v=\dot w^T$, and $g^T=K\dot v$ with same $K$ as in \eqref{term:reverse-minor}. In a separated double word $(-\mathbf a,+\mathbf b)$ with $\mathbf a,\mathbf b\in\Red(v)$, let $p$ be the product through the current letter in its own part, ignoring signs.

\begin{lemma}[Zeros in a separated word]\label{cls:diagonal-zero-pattern}
At $\eta^T$ a minor variable is zero exactly in the following cases.
\begin{center}
\normalfont\small
\setlength{\tabcolsep}{4pt}
\begin{tabular}{@{}llll@{}}
\toprule
Letter & Minor up to sign & Occurrence of $k$ & Condition\\
\midrule
$-k$ & $\Delta_{pI_k,I_k}(K)$ & First in $\mathbf a$
 & Neither $k-1$ nor $k+1$ occurs earlier.\\[2pt]
$+k$ & $\Delta_{vI_k,pI_k}(K)$ & Second-to-last in $\mathbf b$
 & The last $k$ swaps consecutive values.\\
\bottomrule
\end{tabular}
\end{center}
\end{lemma}

\begin{proof}
For the two minors $\Delta_{yI_k,xI_k}(K)$ in the table take $(x,y)=(e,p)$ and $(p,v)$ respectively. Match the common indices on the diagonal. For each remaining
row $a\in A:=yI_k\setminus xI_k$ and column $b\in B:=xI_k\setminus yI_k$,
we have
\[
 x^{-1}(b)\le k<x^{-1}(a),\qquad
 y^{-1}(a)\le k<y^{-1}(b).
\]

Set $\Delta_{yI_k,xI_k}(K)=0$, since $x\le_R y\le_R v=w^{-1}$, $b<a$ and $w(a)<w(b)$, we know every pair in $A\times B$ is available except possibly $(\min A,\max B)$ when $a-b=1$ by Lemma~\ref{term:matching}. It also gives a nonzero matching monomial whenever $|A|\ge2$. Thus vanishing forces $A=\{b+1\}$ and $B=\{b\}$. Also, every nonzero entry has $a-b=0$ or $a-b\ge2$, so no nonzero term can give this difference. Hence
\[
 \Delta_{yI_k,xI_k}(K)=0
 \quad\Longleftrightarrow\quad
 \sum_{a\in yI_k}a-\sum_{b\in xI_k}b=\sum_{a\in A}a-\sum_{b\in B}b=1.
\]

We notice only letter $k$ increases the sum, by the difference of the two values swapped. For $-k$ the prefix must contain just one $k$ swapping $k,k+1$, which means neither adjacent label occurs earlier. For $+k$ exactly one $k$ must remain after the current letter and it must swap consecutive values. One of these will give the position of the vanishing minor variable in the separated word.
\end{proof}

For the matrix $g$ in Section~\ref{cls:sec-diagonal-family}, take $\mathbf a=\mathbf b=21321$ for $v=4312$. At $g^T$ the zeros are the first $-2$ and the second-to-last $+1$, since the last $1$ swaps $3,4$. Circles mark zeros and boxes their mutable neighbors.
\[
\renewcommand{\arraystretch}{1.18}
\begin{array}{c|ccccc|ccccc}
 \text{position}&1&2&3&4&5&6&7&8&9&10\\
 \text{letter}&-1&-2&-3&-1&-2&+1&+2&+3&+1&+2\\
 x_t(g)&\mathbf0&-2&3&-2&-15&5&\mathbf0&1&1&1
\end{array}
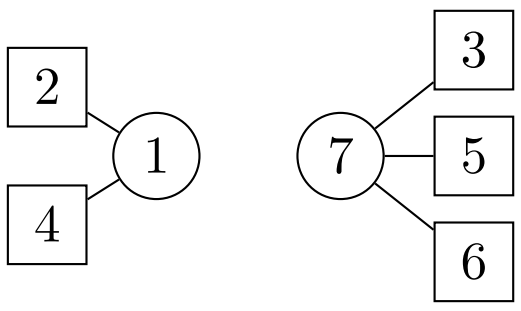
\qquad
\begin{tikzpicture}[baseline=-.6ex,x=.84cm,y=.7cm,
 zpos/.style={circle,draw,minimum size=5.7mm,inner sep=1pt},
 upos/.style={draw,minimum size=5.2mm,inner sep=1pt},every node/.style={font=\small}]
 \node[zpos] (a) at (0,0) {$1$};
 \node[upos] (b) at (-.86,.65) {$2$};
 \node[upos] (c) at (-.86,-.65) {$4$};
 \node[zpos] (d) at (1.45,0) {$7$};
 \node[upos] (e) at (2.5,1) {$3$};
 \node[upos] (f) at (2.5,0) {$5$};
 \node[upos] (h) at (2.5,-1) {$6$};
 \draw (b)--(a)--(c) (e)--(d)--(f) (d)--(h);
\end{tikzpicture}
\]
Write $ab$ for $\{a,b\}$ in minors. The final $+2$ gives $x_7=A_2^+=\Delta_{34,13}$ by \eqref{mix:terminal-equations}. However, after two steps of mutation, we get non-zero variables
\[
 x'_1=\Delta_{13,34},\qquad
 x'_7=\Delta_{23,12}\Delta_{34,34}-\Delta_{34,12}\Delta_{23,34}.
\]
Their values at $g$ are $5,2$. This imply $g$ is covered by the full cluster chart, but not by the BFZ-reduced word chart.

\subsection{The incidence graph}
\label{cls:sec-diagonal-forest}

We will construct a canonical word $\mathbf a$ for each permutation by move the image of $n$ to the right, then the image of $n-1$, and so on. For $v=4312$ we get
\[
 1234\xrightarrow[r_4=2]{2,3}1342
 \xrightarrow[r_3=1]{1,2}3412
 \xrightarrow[r_2=1]{1}4312,
 \qquad \mathbf a=23121.
\]

Let $a_k$ count the occurrences of $k$ in $\mathbf a$. We will use the separated double word $(-\mathbf a,+\mathbf a)$, and we write $N_k,P_k$ for the negative and positive zeros of label $k$ at $\eta^T$. Write $u_k,F_k^+$ for the last negative and positive $k$ respectively. We call a nonzero mutable position a unit.

Two key observations about this construction will be useful:
\begin{itemize}
\item[(i)] \hypertarget{cls:canonical-reduced}{}Before moved to $j$, $v(j)$ only go through larger values. Thus $\mathbf a$ is reduced.
\item[(ii)] \hypertarget{cls:canonical-consecutive}{}Only the first swap of a block can interchange consecutive values. 
\end{itemize}

\begin{lemma}[Incidences in the separated seed]\label{cls:canonical-cactus}
For $w$ as in Proposition~\ref{cls:diagonal-escape}, the zeros are independent. Their incidence graph with the units is a simple forest.
\end{lemma}

\begin{proof}
\emph{Negative zeros.} By observation~\hyperlink{cls:canonical-reduced}{(i)}, $\mathbf a$ is reduced. By Lemma~\ref{cls:diagonal-zero-pattern}, neither $k-1$ nor $k+1$ appears earlier in the word for a zero position $k$. Since the earliest $k$ label gives the zero minor variable, the negative zeros have pairwise nonadjacent labels and are independent.

A negative zero $N_j$ has no positive neighbor. Indeed, it precedes both adjacent labels, so we can move this $j$ to the end of the reversed word for $w$. Lemma~\ref{term:core-exclusion} gives $a_j\ge2$, so the interval of $N_j$ ends before the positive part. By \eqref{mix:inclined-rule}, a neighbor $h$ of label $j\pm1$ satisfies $N_j<h<N_j^+<h^+$, since nesting would give two negative inner endpoints. Thus $N_j$ has at most one neighbor of each label. The same argument as in Lemma~\ref{term:forest} gives a forest.

\emph{Positive zeros.} By Lemma~\ref{cls:diagonal-zero-pattern}, the last $k$ after a positive zero $P_k$ swaps consecutive values. For the reduced word we construct, we know from observation~\hyperlink{cls:canonical-consecutive}{(ii)} that it starts a block. Since the block endpoints decrease, the block of $P_k$ continues to $k+1$ at the next position $t$.

At positions $k,k+1,k+2$ the two swaps give
\[
 (x,y,z)\xrightarrow{P_k}(y,x,z)\xrightarrow{t}(y,z,x),\qquad x<y<z.
\]
Here $x<y$ by observation~\hyperlink{cls:canonical-reduced}{(i)}, and $y<z$ since the previous moves preserve the order of the remaining values. Since $F_k^+$ swaps consecutive values, no block between $P_k$ and $F_k^+$ can start with an adjacent label. Indeed, a block starting with $k-1$ would contain another $k$, while one starting with $k+1$ would, by observation~\hyperlink{cls:canonical-reduced}{(i)}, increase the gap between the two values by replacing $z$ with a larger value while $y$ stays at position $k$, making it impossible for $F_k^+$ to swap consecutive values. No intervening block contains $k$ or starts with $k\pm1$, so $t$ is the only position of adjacent label in this interval. Thus $F_k^+$ swaps $y,z$ and $z=y+1$.

If $P_{k+1}$ also exists, the last $k+1$ starts a block by observation~\hyperlink{cls:canonical-consecutive}{(ii)}. This block comes after $F_k^+$ since $t$ does not start a block. Thus every block containing $k$ contains $k+1$, and one more starts with $k+1$. The $k+1$ just after $F_k^+$ precedes $F_{k+1}^+$. Hence
\[
 F_k^+<P_{k+1},\qquad a_{k+1}\ge a_k+1.
\]
The first inequality separates the two intervals, so positive zeros are independent.

By \eqref{mix:inclined-rule}, a positive inclined neighbor of $P_k$ can only be $t$ or its predecessor, since nesting would give two positive inner endpoints. $P_k$ therefore meets only labels $k,k+1$. Thus positive zeros sharing a unit have consecutive labels. Only $P_{j-1},P_j$ can share a positive unit of label $j$, and it must be the $j$ preceding $P_j$ by \eqref{mix:horizontal-rule}. The same argument as in Lemma~\ref{term:forest} gives a forest.

\emph{Joining the two forests.} For a positive zero $P_k$ we first show that
$P_k$ has a negative neighbor iff $a_k=2$.
By Lemma~\ref{cls:diagonal-zero-pattern}, $P_k$ is the second-to-last positive $k$, so exactly $a_k-2$ positive $k$'s precede it. If $a_k=2$, then $P_k$ is the first positive $k$. Its predecessor is $u_k$, the last negative $k$, giving a horizontal edge by \eqref{mix:horizontal-rule}.

Suppose $a_k\ge3$. An earlier block contains $k$, so the horizontal neighbor $P_k^-$ is positive. Since the block endpoints decrease, this earlier block also contains $k+1$.

Now consider an inclined edge from a negative position $i$ to $P_k$. Since $P_k$ and its successor $F_k^+$ have the same sign, \eqref{mix:inclined-rule} requires $P_k<i^+<F_k^+$. Thus $i^+=t$. As $i$ is negative, $t$ must be the first positive $k+1$, contradicting the earlier occurrence of $k+1$. This proves the claim.

For $a_k=2$ the same rules give
\[
\begin{array}{c|c|l}
 \text{Edge to }P_k & \text{Negative neighbor} & \text{Condition}\\ \hline
 \text{Horizontal} & u_k & \text{Always}\\
 \text{Inclined} & u_{k+1} & t\text{ is the first positive }k+1
\end{array}
\]

\emph{Cycles through positive trees.} For the study of cycles we use three facts.
\begin{enumerate}
\item\label{cls:least-positive-zero} In each positive tree the counts $a_k$ are at least two and increase with the labels. Thus only the zero $P_k$ of least label can have $a_k=2$ and meet the negative part.
\item\label{cls:positive-tree-path} By fact~\eqref{cls:least-positive-zero}, a simple cycle meeting this tree must enter and leave at $P_k$. It passes through $u_k$--$P_k$--$u_{k+1}$ without visiting any other vertex of the tree.
\item\label{cls:disjoint-unit-pairs} These paths have disjoint pairs of units for different trees. Otherwise we would have $a_k=a_{k+1}=2$ for two consecutive positive zeros.
\end{enumerate}

Since both parts are forests, every simple cycle contains a path $u_k$--$P_k$--$u_{k+1}$ by fact~\eqref{cls:positive-tree-path}. By fact~\eqref{cls:disjoint-unit-pairs}, the vertices just before and after this path are negative zeros.

For this path, $t$ is the first positive $k+1$, so the first $k$ precedes the first $k+1$ in both parts. Hence $N_{k+1}$ is absent. Since $P_k$ is the first positive $k$, we have $y=k+1$ and $z=k+2$ in the two swaps above. By observation~\hyperlink{cls:canonical-reduced}{(i)}, an earlier $k+2$ would have increased the value at position $k+2$, since no $k+1$ had occurred. Thus the first $k+1$ precedes every $k+2$ in both parts, so $N_{k+2}$ is also absent.

\begin{samepage}
By the BFZ rules, $u_k$ can meet only $N_{k-1},N_k$ among negative zeros, and $u_{k+1}$ only $N_k$. If $N_k$ exists, it meets $u_k$ horizontally and excludes $N_{k-1}$. The dashed edges below are optional.
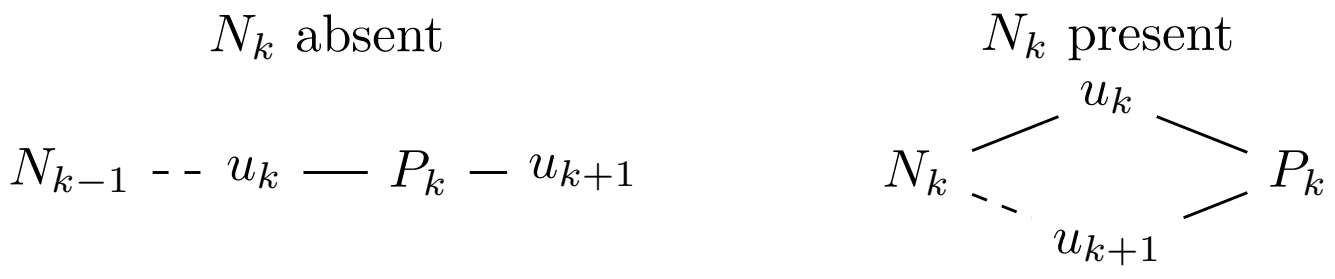
\begin{center}
\begin{tikzpicture}[x=.87cm,y=.83cm,every node/.style={font=\small},
   line width=.55pt]
  \node at (1.95,1.08) {$N_k$ absent};
  \node (ga) at (0,0) {$N_{k-1}$};
  \node (gu) at (1.4,0) {$u_k$};
  \node (gp) at (2.65,0) {$P_k$};
  \node (gv) at (3.9,0) {$u_{k+1}$};
  \draw (gu)--(gp)--(gv);
  \draw[dashed] (ga)--(gu);
  \begin{scope}[xshift=5.6cm]
    \node at (1.45,1.08) {$N_k$ present};
    \node (hn) at (0,0) {$N_k$};
    \node (hu) at (1.45,.60) {$u_k$};
    \node (hp) at (2.9,0) {$P_k$};
    \node (hv) at (1.45,-.60) {$u_{k+1}$};
    \draw (hn)--(hu)--(hp)--(hv);
    \draw[dashed] (hn)--(hv);
  \end{scope}
\end{tikzpicture}
\end{center}

\end{samepage}

\emph{The forest structure.} The cycle must meet $N_k$ at $u_{k+1}$. In this case $N_k$ is also the only possible negative zero at $u_k$, so the cycle is
\[
 N_k\,\text{--}\,u_k\,\text{--}\,P_k\,\text{--}\,u_{k+1}\,\text{--}\,N_k.
\]
If $k>1$, no $k-1$ precedes the first $k$ since $N_k$ exists, and none occurs between the two $k$'s. Thus both $k$'s precede every $k-1$. By commuting letters we can put all labels at least $k$ first, giving an ordered cut of $v$ after $k-1$.

If $k=1$, the edge from $N_1$ to $u_2$ requires $N_1<u_2<N_1^+=u_1$ by \eqref{mix:inclined-rule}. There is no $2$ before the first $1$ and just one between the two $1$'s. Since $u_2$ is the last negative $2$, this is the only $2$ in $\mathbf a$. It precedes every $3$, giving an ordered cut after $2$ since $n\ge4$.

In either case reversing the word gives an ordered cut of $w=v^{-1}$, a contradiction. Thus the incidence graph is a forest.
\end{proof}

\begin{proof}[Proof of Proposition~\ref{cls:diagonal-escape}]
By Lemma~\ref{lem:transpose-atlases}, reversing the word and changing signs gives the same incidences at $\eta$ as at $\eta^T$. Thus Lemma~\ref{cls:canonical-cactus} gives independent zeros, and the support graph of $M_E$ for the double zeros is a subgraph of the forest. All nonzero entries are $\pm1$ by Section~\ref{bg:bfz-arrow-rules}. Since $\Stab_{\Dil}(\eta)=1$ by Section~\ref{cls:sec-diagonal-family}, Theorem~\ref{thm:local-peeling} gives a reachable seed torus containing $\eta$. It meets our family in a nonempty open set, all of which lies in $\Drw$.
\end{proof}

\begin{proof}[Completion of the proof of Theorem~\ref{thm:classification}]
If $w$ contains a pattern in $\mathcal B$, apply Proposition~\ref{cls:diagonal-escape} to the factor chosen above. At each cut take any point on a word torus of the other factor. Proposition~\ref{cls:ordered-product} then gives a point of $\Ufull\setminus\Urw$ on $G^{w,w}$. This proves the remaining implication $(1)\Rightarrow(4)$.
\end{proof}

\begin{remark}
For any $v\in S_n$ take a generic $K\dot v$ with $K$ lower unitriangular, with independent entries $K_{ab}$ for $a>b+1$ and $v^{-1}(a)<v^{-1}(b)$ and all other entries below the diagonal zero. Lemma~\ref{cls:diagonal-zero-pattern} still holds since the matching argument uses only this pattern. For the canonical word the zeros are independent and their incidence graph is a simple cactus.

Indeed, if $a_k=1$, then $N_k$, when present, is isolated. Its successor is frozen, and any intervening adjacent letter is negative with successor either negative or after the positive $k$, so \eqref{mix:inclined-rule} excludes both cases. For $a_k\ge2$ the successor of $N_k$ is negative as before. Thus the proof of Lemma~\ref{cls:canonical-cactus} up to the ordered cuts gives only the four-cycles $N_k$--$u_k$--$P_k$--$u_{k+1}$--$N_k$. Distinct such cycles have different labels $k$ and disjoint pairs of units by fact~\eqref{cls:disjoint-unit-pairs}, so they are vertex-disjoint.
\end{remark}

\newpage
\section{Coxeter pairs and cells with a longest permutation}
\label{sec:mixed}

Among permutations of full support, the Coxeter elements have minimum length and $w_0$ has maximum length. For Coxeter pairs we compare the orders of adjacent labels. For $(w_0,v)$ we use the terminal core of Section~\ref{term:sec-coverage} to solve the equations of Section~\ref{cls:sec-diagonal-family}.

\subsection{Coxeter pairs}
\label{cls:coxeter-pairs}

A Coxeter element uses each simple reflection once. In a double word for two such elements, only the first occurrence of each label is mutable.

\begin{theorem}\label{cls:coxeter-equality}
For Coxeter elements $c,d\in S_n$,
\[
 \Dfull(G^{c,d})=\Drw(G^{c,d})\quad\Longleftrightarrow\quad c=d.
\]
\end{theorem}

\begin{proof}
If $c=d$, then $G(c)$ is connected. Indeed, a first component of size $k<n$ would give $cI_k=I_k$, contrary to full support. With $\ell(c)=n-1$ edges it is a tree. Equality follows from Lemma~\ref{cls:pattern-blocks} and Theorem~\ref{thm:classification}.

Suppose $c\ne d$. For each $k$, the scanning algorithm \eqref{eq:word-label} gives
\[
\begin{array}{c|cc}
 \text{First occurrence of label }k & -k & +k\\ \hline
 \text{Mutable minor}&X_k^-=\Delta_{cI_k,d^{-1}I_k}&X_k^+=\Delta_{I_k,I_k}.
\end{array}
\]
For $-k$ both omitted factors fix $I_k$. For $+k$ neither product uses $s_k$. Thus $X_j^-=X_j^+=0$ for one $j$ excludes every word torus.

Some adjacent labels $i,j$ occur in opposite orders, since otherwise commutations would match the two words from left to right. Write the words as $\mathbf a\,j\,\mathbf b$ and $\mathbf p\,j\,\mathbf q$, with $i$ in $\mathbf a$ and $\mathbf q$. Use the shuffle
\[
 (-\mathbf a,+\mathbf p,-j,+j,-\mathbf b,+\mathbf q).
\]
Swapping $-j,+j$ exchanges $X_j^-$ and $X_j^+$ by mutation \cite[Remark~2.14]{BFZ}. Index the mutable positions by label. Lemma~\ref{lem:independent-strata} with $Z=E=\{j\}$ gives a point with $X_j^-=X_j^+=0$ and all other mutable variables nonzero. The order $-i,-j,+j,+i$ makes $i$ a private unit neighbor of $j$ by \eqref{mix:inclined-rule}. Thus mutations at $i$ then $j$ cover this point by \eqref{eq:regular-repair}.
\end{proof}

\begin{example}\label{cls:coxeter-example}
For $c=s_1s_2$, $d=s_2s_1$ and $(-1,-2,+2,+1)$ take
\[
 x=\begin{pmatrix}1&1&0\\1&1&1\\0&-1&-1\end{pmatrix}\in G^{c,d},
 \qquad
 a=X_1^-=1,\quad b=X_2^-=0,\quad b'=X_2^+=0.
\]
The inner pair exchanges $b$ and $b'$. Mutating the outer pair first and then the inner pair gives $a'$ and $z$. With frozen values $(1,1,-1,1)$ at $(-2,-1,3,4)$ we get $aa'=b-1$ and, by \eqref{eq:regular-repair}, $az=1+b'$.
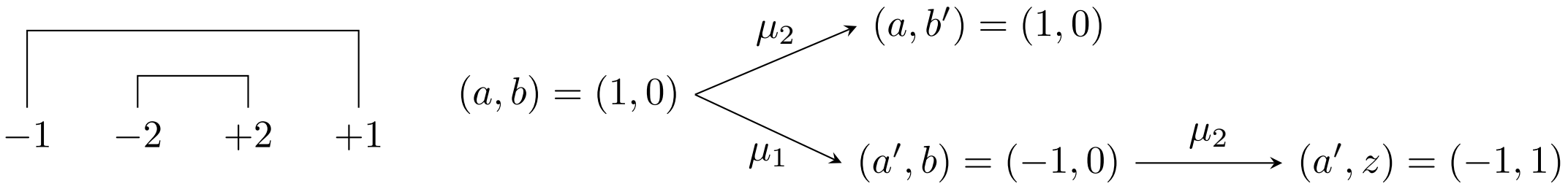
\[
\begin{tikzpicture}[x=1cm,y=1cm,baseline=-.5ex,>=stealth,font=\small]
 \foreach \l/\k in {0/-1,1/-2,2/+2,3/+1}
   \node (a\l) at (\l,-.38) {$\k$};
 \draw (a0.north)--(0,.58)--(3,.58)--(a3.north);
 \draw (a1.north)--(1,.17)--(2,.17)--(a2.north);
 \node (s) at (4.9,0) {$(a,b)=(1,0)$};
 \node (u) at (8.7,.62) {$(a,b')=(1,0)$};
 \node (v) at (8.7,-.62) {$(a',b)=(-1,0)$};
 \node (t) at (12.7,-.62) {$(a',z)=(-1,1)$};
 \draw[->] (s.east)--node[above] {$\mu_2$} (u.west);
 \draw[->] (s.east)--node[below] {$\mu_1$} (v.west);
 \draw[->] (v.east)--node[above] {$\mu_2$} (t.west);
\end{tikzpicture}
\]
\end{example}

\subsection{Gauss decomposition and seed tori}
\label{mix:gauss-section}

We want to keep the mutations covering $L$ in Proposition~\ref{cls:one-sided-escape} in order to pass to $LDU$. For the upper unitriangular group $N$ put $N_v=N\cap B^-\dot vB^-$. On the open set $X^\circ$ where all leading principal minors are nonzero, Gauss decomposition gives
\begin{equation}\label{mix:gauss-product}
 N^-_u\times H\times N_v\xrightarrow{\ \sim\ } X^\circ\subseteq G^{u,v},
 \qquad (L,D,U)\longmapsto LDU .
\end{equation}
Indeed, $DU\in B$ and $LD\in B^-$ reduce the two Bruhat conditions to $L\in N^-_u$ and $U\in N_v$. We use transpose for the seed tori on $N_v$.

\begin{proposition}[Gauss product coverage]\label{mix:gauss-coverage}
Let $T_-\subseteq N^-_u$ and $T_+\subseteq N_v$ be reachable one-sided seed tori. Then $T_-\times H\times T_+$ in \eqref{mix:gauss-product} is a reachable seed torus of $G^{u,v}$. In particular,
\begin{equation}\label{mix:coverage-inclusion}
 \Ufull(N^-_u)\times H\times\Ufull(N_v)
 \ \subseteq\ \Ufull(G^{u,v}).
\end{equation}
\end{proposition}

\begin{proof}
\emph{Shared minors.} Take $s=(+\mathbf b,-\mathbf a)$ with $\mathbf a\in\Red(u)$, $\mathbf b\in\Red(v)$. For $x=LDU$ put $h_i=\Delta_{I_i,I_i}(D)$. The scan passes through $(e,e)$. By triangularity the two types of states give
\[
\begin{array}{c|l}
 (e,q)&\Delta_{I_i,qI_i}(DU)=h_i\Delta_{I_i,qI_i}(U)\\
 (p,e)&\Delta_{pI_i,I_i}(LD)=h_i\Delta_{pI_i,I_i}(L).
\end{array}
\]
The last positive $i$, or the artificial $-i$ if $i$ is absent from $\mathbf b$, carries $h_i=\Delta_{I_i,I_i}(x)$. We call it the middle index of $i$.

In both one-sided seeds $h_i$ is frozen. In $s$ the last positive $i$ is mutable if a negative $i$ follows. We freeze it to use the one-sided mutations and keep its row for exchanges on both sides.

\emph{Exchange columns.} Write the one-sided extended matrices as $\binom{\widehat B_\pm}{H_\pm}$ with $H_\pm$ the rows of the $h_i$. Deleting the middle columns and putting these rows last gives
\begin{equation}\label{mix:extended-block-matrix}
 \widetilde B_s^{\mathrm{fr}}=
 \begin{pmatrix}
  \widehat B_+&0\\
  0&\widehat B_-\\
  H_+&H_-
 \end{pmatrix}.
\end{equation}

Outside the middle rows, each positive or artificial $k$ has $k^+$ in $+\mathbf b$. Thus $k<k^+<l$ for $l$ in $-\mathbf a$, giving both zero blocks by \eqref{mix:horizontal-rule} and \eqref{mix:inclined-rule}. Within each part the successors stay the same.

For $H_-$, the middle index replaces the artificial $-i$ of $-\mathbf a$. Both precede $-\mathbf a$ with the same successor, the first negative $i$ if present. Neither rule uses the sign of the earlier endpoint. For $H_+$, any new successor lies after $+\mathbf b$, so the interval tests are unchanged.

\emph{Mutations.} Across the two parts $b_{kl}=0$, so mutating at $k$ fixes column $l$ and preserves both zero blocks. Thus the sequences for $T_\pm$ in $s$ give the same exchanges as on $DU$ and $LD$. Since the $h_i$ stay nonzero, the resulting torus lies in $X^\circ$ and equals $T_-\times H\times T_+$ by Section~\ref{sec:terminal} and its transpose. Taking unions gives \eqref{mix:coverage-inclusion}.
\end{proof}

\subsection{Strictness for a longest permutation}
\label{sec:longest}

We now use the same lower factor $L$ for every $v$. Since $w_0I_j$ consists of the last $j$ rows, the positive terminal equations will prescribe only entries on the first superdiagonal of $U$.

\begin{theorem}[A longest permutation]\label{thm:longest}
For $n\ge4$ and all $u,v\in S_n$,
\[
 \Dfull(G^{w_0,v})\subsetneq\Drw(G^{w_0,v}),\qquad
 \Dfull(G^{u,w_0})\subsetneq\Drw(G^{u,w_0}).
\]
\end{theorem}

\begin{proof}
\emph{Two expressions for the same point.} Since $G(w_0)$ is complete, $w_0$ is ordered indecomposable by Lemma~\ref{cls:cut-graph}. Take a general $L\in Z_*\subset N^-_{w_0}$. All $A_i(L)$ vanish by Lemma~\ref{term:core-exclusion}, and Proposition~\ref{cls:one-sided-escape} gives a reachable seed torus containing $L$. By \eqref{term:gaussian} and \eqref{term:coordinate},
\begin{equation}\label{mix:schubert-gauss}
 Q\dot w_0=LD_0V,\qquad Q_{a,a+1}=0\quad(1\le a<n).
\end{equation}
For $U\in N_v$ this gives
\begin{equation}\label{mix:column-change}
 \boxed{x=LD_0U=Q\dot w_0(V^{-1}U)}.
\end{equation}
Use the first for $A_i^-$ and the second for $A_j^+$ in \eqref{mix:terminal-equations}. Put $M=V^{-1}U$. Since $Q$ acts on the last $j$ rows by an upper unitriangular matrix, we get
\[
\begin{array}{c|l}
 i\in D_R(w_0)& A_i^-(x)=\Delta_{I_i,I_i}(D_0)A_i(L)=0\\[3pt]
 j\in D_R(v)& A_j^+(x)=\pm\Delta_{I_j,I'_j}(M)
 =\pm M_{j,j+1}=\pm(U_{j,j+1}-V_{j,j+1}).
\end{array}
\]

\emph{The prescribed entries.} We need $U_{j,j+1}=V_{j,j+1}$ for $j\in D_R(v)$. To see that the targets are generically nonzero, cancel the leading minor of $LD_0$ to get
\begin{equation}\label{mix:schubert-upper-entry}
 V_{j,j+1}=
 \frac{\Delta_{I_j,I'_j}(Q\dot w_0)}{\Delta_{I_j,I_j}(Q\dot w_0)}
 =\pm\frac{\Delta_{w_0s_j I_j,I_j}(Q^T)}
               {\Delta_{w_0 I_j,I_j}(Q^T)}.
\end{equation}
For $w_0$ the free entries of $Q^T$ are those of $K$ in Lemma~\ref{term:matching}. With $q=w_0s_j\le_R w_0^{-1}$ we have
\[
 \sum_{a\in qI_j}a-\sum_{a\in I_j}a=j(n-j)-1\ge n-2\ge2.
\]
Hence $qI_j\ne I'_j$ and the numerator is generically nonzero by Lemma~\ref{term:matching}. By irreducibility of $Z_*$ (Proposition~\ref{term:cut-geometry}), the open set covered above meets the locus where all $V_{j,j+1}\ne0$.

\emph{Choosing the upper factor.} For each $j\in D_R(v)$ take a reduced word for $v$ ending in $j$. The preceding $j$, possibly artificial, carries $\Delta_{I_j,I'_j}(U)=U_{j,j+1}$ by \eqref{eq:word-label}. Take $U$ in the intersection of these word tori, with $U=I$ for $v=e$. This is possible since $N_v\simeq N^-_{v^{-1}}$ is irreducible by Proposition~\ref{term:cut-geometry} with the empty cut. The adjacent ratios of $h=\diag(t_1,\ldots,t_n)\in\GL_n(\C)$ can be chosen independently. Set
\begin{equation}\label{mix:rescale}
 \frac{t_j}{t_{j+1}}=\frac{V_{j,j+1}}{U_{j,j+1}}\quad(j\in D_R(v)),
 \qquad \widehat U=hUh^{-1}.
\end{equation}
Conjugation rescales each minor, so $\widehat U$ stays in the same word torus and $\widehat U_{j,j+1}=V_{j,j+1}$ for each required $j$.

At $x=LD_0\widehat U$ all terminal minors in \eqref{mix:terminal-equations} vanish. Hence $x\in\Drw$, while Proposition~\ref{mix:gauss-coverage} puts $x$ in $\Ufull$. Transpose $G^{w_0,u^{-1}}$ by Lemma~\ref{lem:transpose-atlases} for the second assertion.
\end{proof}

For $n=3$ and $v=e$ the two deep loci agree by Section~\ref{sec:background}, so the bound is sharp.

\begin{example}\label{mix:four-example}
Take $(w_0,v)=(4321,3214)$ and let $\dot w_0$ have ones on the antidiagonal. Setting $Q_{13}=Q_{14}=Q_{24}=1$ in \eqref{mix:schubert-gauss} gives $D_0=\diag(1,-1,1,-1)$. Since $D_R(v)=\{1,2\}$, only $V_{12}=1$ and $V_{23}=-1$ are needed. Take $h=\diag(-1,-1,1,1)$.
\[
 \underbrace{\begin{pmatrix}1&1&-1&0\\0&1&1&0\\0&0&1&0\\0&0&0&1\end{pmatrix}}_{U}
 \ \xrightarrow{\ hUh^{-1}\ }\
 \underbrace{\begin{pmatrix}1&1&1&0\\0&1&-1&0\\0&0&1&0\\0&0&0&1\end{pmatrix}}_{\widehat U}
 \ \xrightarrow{\ LD_0\,\cdot\ }\
 \underbrace{\begin{pmatrix}1&1&1&0\\1&0&2&0\\0&1&0&0\\1&0&1&-1\end{pmatrix}}_{x}.
\]
Write $12$ for $\{1,2\}$ and similarly for other index sets. For $U$ the frozen minors $U_{13},\Delta_{12,23}(U)$ are $-1,2$, and $U_{12}=U_{23}=1$. Thus $\widehat U$ is in a word torus and its two prescribed entries agree with $V$. All terminal minors of $x$ vanish by \eqref{mix:column-change}.

For $(+1,+2,+1,-1,-2,-3,-1,-2,-1)$ the mutable values in positions $(1,2,3,4,5,7)$ are $(1,-1,1,1,1,0)$. To identify the exchange partner at $7$, use the minor identity
\[
 g_{31}\Delta_{24,12}(g)
 =\Delta_{23,12}(g)g_{41}+g_{21}\Delta_{34,12}(g)
 \qquad(g\in G^{4321,3214}).
\]
The right side is the exchange polynomial at $7$, so the pair is $A_1^-,A_2^-$. Thus at $x$ position $7$ is a double zero with private unit neighbor $4$. By \eqref{eq:regular-repair}, mutating at $4$ then $7$ gives new values $1,-1$ and covers $x$.
\end{example}

For general double-reduced words, the situation is more complex. In the diagonal and one-sided cases, equality reduces to blocks on at most three coordinates by Theorem~\ref{thm:classification}. This suggests the following extension.

\medskip
\noindent\textbf{A False Conjecture.}
\emph{If $n\ge4$ and $u,v\in S_n$ are permutations with no common ordered cut, then
\mbox{$\Dfull(G^{u,v})\subsetneq\Drw(G^{u,v})$}.}

\begin{remark}[A minimal counterexample]\label{mix:crossed-pair}
Keep $v=3214$ from Example~\ref{mix:four-example} and take $u=1432$.
Then $v$ rules out the cut after $1$ and $u$ the cut after $2$, yet
\[
 \Dfull(G^{1432,3214})=\Drw(G^{1432,3214}).
\]
The reduced words for $u$ are $232,323$ and those for $v$ are $121,212$.
Only the label $2$ is shared. Given a mutable letter and its successor,
commute letters of opposite signs and distinct labels until the two
are adjacent if their signs differ, or form the ends of a three-letter
braid if their signs agree. The swap or braid realizes the prescribed
mutation \cite[Remark~2.14]{BFZ}. Thus the word seeds are closed under mutation. This is the only counterexample with $n\le4$ except for the symmetric case.

\end{remark}

\newpage
\section{Conclusions and open questions}
\label{sec:conclusions}

For mixed pairs, ordered products reduce the classification problem, and Theorem~\ref{thm:longest} constructs a point separating the atlases when one permutation is longest and $n\ge4$. For a fixed component, applying Theorem~\ref{thm:local-peeling} depends on finding a seed with the required pattern of zeros at its generic point. The last question concerns the components of the one-sided word deep locus and the specializations of their generic points.

\begin{enumerate}[label=\textup{(\arabic*)},leftmargin=*,itemsep=5pt]
\item What kind of mixed pairs $(u,v)$ with no common ordered cut satisfy $\Dfull=\Drw$? Ordered products reduce the general classification to these pairs. For a strict pair, one possible construction is to choose a minimal mixed terminal cut and solve the upper parameter equations for a point in $\Drw\cap\Ufull$.

\item Suppose the generic point of a word-deep component has trivial dilation stabilizer. Can mutation reach a seed in which the zeros are pairwise nonadjacent, the support graph of $M_E$ is a forest or a cactus, and every nonzero entry of $M_E$ is $\pm1$?

\item Which components occur in the one-sided word deep locus? For a component whose generic point belongs to a reachable seed torus, which special points lie in $\Dfull$?

\item  Could equality for double words still be characterized by finitely many forbidden pairs of patterns, read at the same positions in $u$ and $v$ and standardized separately?
\end{enumerate}


\begingroup\small\raggedright

\endgroup

\end{document}